\documentclass{amsart}

\usepackage{amsmath, amsthm, amssymb}
\usepackage{mathtools}
\usepackage{comment}
 \usepackage{todonotes}
\usepackage{cite}
\usepackage{tikz}
\usetikzlibrary{positioning}

\theoremstyle{definition}

\newtheorem{thm}{Theorem}[section]
\newtheorem{theorem}[thm]{Theorem}
\newtheorem*{thm*}{Theorem}
\newtheorem{lemma}[thm]{Lemma}
\newtheorem{lem}[thm]{Lemma}
\newtheorem{defn}[thm]{Definition}
\newtheorem{claim}[thm]{Claim}
\newtheorem{prop}[thm]{Proposition}
\newtheorem{cor}[thm]{Corollary}

\newtheorem{remark}[thm]{Remark}
\newtheorem{fact}[thm]{Fact}
\newtheorem{question}[thm]{Question}
\newtheorem{ex}[thm]{Exercise}
\newtheorem{example}[thm]{Example}

\newtheorem{obs}[thm]{Observation}

\newcommand{\thistheoremname}{}
\newtheorem{genericthm}[thm]{\thistheoremname}

\renewcommand{\subset}{\subseteq}
\renewcommand{\P}{\mathbb{P}}

\renewcommand{\L}{\mathcal{L}}

\newcommand\lto{\longrightarrow}
\newcommand\force{\Vdash}

\newcommand\R{\mathbb{R}}
\newcommand\N{\mathbb{N}}

\newcommand\Q{\mathbb{Q}}
\newcommand\C{\mathbb{C}}

\newcommand\col{\mathrm{Col}}

\DeclareMathOperator{\dom}{dom}

\DeclareMathOperator{\hod}{HOD}

\newcommand{\set}[2]{ \left\{ #1 :\, #2 \right\} }
\newcommand{\seqq}[2]{ \left( #1 :\, #2\right) }

\title{Virtual equivalence classes, Vaught's conjecture, and Borel reducibility}
\author{Assaf Shani}
\date{}

\begin{document}

\maketitle

\begin{abstract}
    Virtual equivalence classes have played an important role in the study of definable violations of the continuum hypothesis. In particular, these are central in various (positive) results about the topological Vaught's conjecture. More recently, these have been used to study Borel reducibility. We present here a short introduction to virtual equivalence classes, with an emphasis on these applications.
\end{abstract}

In set theory, a \emph{virtual} object is one that exists in a generic extension. This note aims to introduce the study of virtual equivalence classes, and its applicability, particularly towards questions about Borel reducibility and Vaught's conjecture. The emphasis will be on the unifying aspect of this approach. For example, we will present proofs of the topological Vaught's conjecture for CLI groups (a result due to Becker) and Harrington's theorem on models of size $\aleph_1$ for counterexamples to the $\mathcal{L}_{\omega_1,\omega}$-Vaught conjecture, as well as a result on Scott sets of size $\aleph_1$ due to Knight and Nadel, and the well known existence of a sequence of Turing degrees satisfying $x'_{n+1} \leq_T x_n$.
With respect to the last two results especially, this note is very much in the spirit of \cite{Miller-forcing-DST-book-2017}, proving things ``the hard way''. Nevertheless, the given treatment of the topological Vaught conjecture is quite simple. We also include an irreducibility result due to Calderoni and Thomas~\cite{Calderoni-Thomas-2019}, for which the only known proof uses virtual classes.

This note will be most attractive to a reader with some background and an interest in set theory. Such reader will find the details reasonable, and the general approach quite pleasing. I hope that any reader interested in Borel reducibility or Vaught's conjecture will also benefit from this note, in particular to get an intuition for what kind of questions may be susceptible to the techniques presented here.

The reader is referred to \cite{Miller-forcing-DST-book-2017} for background on the interaction between descriptive set theory and forcing. Particularly, we assume familiarity with Cohen forcing (in both the combinatorial and topological presentations), collapse forcing, as well as Mostowski and Shoenfield absoluteness.

The paper \cite{Hjorth-1998-Absoluteness-principle} is also a survey of applications of `virtual Borel sets' to descriptive set theory. In a sense the present note can be seen as a continuation of that line of work. 
Chapter~2 of~{Larson-Zapletal-Geometric-Set-Theory} is a systematic study of virtual equivalence classes, the most comprehensive to date. Virtual classes were also studied recently from various perspectives~\cite{Knight-Montalban-Schweber, Kaplan-Shelah-2016, Ulrich-Rast-Laskowski-2017, Shani-reducibility-symmetric-models-21}. This note, while far from comprehensive, attempts to present a more unified storyline. Many of the proofs presented here are different than in other sources.

For an introduction to Borel reducibility the reader is referred to the books \cite{Gao09,Kano08} and the surveys \cite{MottoRos-Survey21,Foreman-Borel-reduction,kechris_tucker-drob_2012,Hjorth-Kechris-recent-developments-2001,Kechris-new-directions-1999}. The book \cite{Kano08} particularly emphasizes forcing techniques. With regards to applications to Borel reducibility, we focus here on techniques rather than state-of-the-art results. In particular we use virtual classes to study well known benchmark equivalence relations such as $E_0, E_0^\N, =^+, E_{\omega_1}$. 

\section{Virtual classes and Vaught's conjecture}

Let $X$ be a Polish space and $E$ an analytic equivalence relation on $X$. An important fact which we use below is that the space $X$ and the equivalence relation $E$ can be reasonably interpreted in any generic extension. We will often relie on Mowstowski's Absoluteness Theorem (see~\cite[Theorem~25.4]{Jec03}) to conclude that the statement $x\mathrel{E}y$ agrees between various models which contain both $x$ and $y$.
The discussion below naturally extends beyond analytic equivalence relations, as long as $E$ can be interpreted in a sufficiently absolute manner.

\begin{defn}[{\cite[17.1.2]{Kano08}}]
Let $\P$ be a forcing poset and $\tau$ and $\P$-name so that $\P\force \tau \in X$. We may think of $\tau$ as a \emph{virtual} member of $X$, or of $[\tau]_E$ as a \emph{virtual equivalence class}.\footnote{A closely related terminology is that of \emph{virtual Borel sets}~\cite{Stern-Lusin-cont-prob-1984, Hjorth-1998-Absoluteness-principle}.} 
Assume further that in any generic extension, given two filters $G_1,G_2\subset\P$ which are generic over the ground model, we have that
\begin{equation*}
    \tau[G_1] \mathrel{E} \tau[G_2].
\end{equation*}
In this case we say that the pair $(\P,\tau)$ is a \emph{stable virtual $E$-class}.\footnote{In~\cite[2.1.1]{Larson-Zapletal-Geometric-Set-Theory} the pair $(\P,\tau)$ is called an \emph{E-pin}.}
\end{defn}
In this case $[\tau]_E$ is an equivalence class in a generic extension, which is ``stable'' in the sense that its interpretation does not depend on the generic filter. We will often omit the adjective `stable' and call $(\P,\tau)$ a virtual $E$-class.

Given $x\in X$ and a poset $\P$, let $\check{x}$ be the canonical $\P$-name for $x$. Then $(\P,\check{x})$ is a stable virtual $E$-class.

\begin{defn}[{\cite[17.1.2]{Kano08}}\footnote{In~\cite[2.3.1]{Larson-Zapletal-Geometric-Set-Theory} the pair $(\P,\tau)$ is said to be \emph{trivial}.}]
    Say that a stable virtual $E$-class $(\P,\tau)$ is \emph{pinned} if there is some $x\in X$ so that 
    \begin{equation*}
        \P\force \check{x}\mathrel{E}\tau.
    \end{equation*}
\end{defn}

\subsection{The definable continuum problem}
In the descriptive set theoretic context, the continuum hypothesis is often identified with a perfect set property: a set is either countable, or admits a definable injective image of $2^\N$. In this sense, a definable set of size $\aleph_1$ can be seen as a violation of the continuum hypothesis.

By classical descriptive set theoretic lore, all analytic sets satisfy the perfect set property (see~\cite[29.1]{Kechris-DST-1995}). The modern wisdom is that any reasonably definable subset of a Polish space satisfies the perfect set property (see~\cite{Kanamori2003-higher-infinite}, page 145 as well as Theorem~27.9 and the following discussion). 

Next, we consider sets defined as quotients of Polish spaces by definable equivalence relations. We have \emph{Silver's dichotomy} (see~\cite[5.3.5]{Gao09}): for any co-analytic equivalence relation $E$ (in particular, any Borel equivalence relation), either there are countably many $E$-classes or there is a perfect set of $E$-inequivalent elements. (That is, the quotient $X/E$ satisfies the continuum hypothesis.)
\begin{example}\label{example: nontrivial pins of E-omega1}
Let $X$ be the Polish space of all linear orderings of $\N$. Define $E_{\omega_1}$ on $X$ by $x\mathrel{E_{\omega_1}}y$ if $x,y$ are isomorphic, or if both are ill-founded. $E_{\omega_1}$ is an analytic equivalence relation with $\aleph_1$ many equivalence classes.

Fix an uncountable ordinal $\alpha$, let $\P_\alpha = \mathrm{Col}(\omega,|\alpha|)$, and let $\tau_\alpha$ be a $\P_\alpha$-name for a member of $X$ of order-type $\alpha$. Then $(\P_\alpha,\tau_\alpha)$ is a non-trivial virtual $E_{\omega_1}$-class.
\end{example}

For a countable first order language $\L$ consider $\mathrm{Mod}(L)$, the Polish space of all $\L$-structures with universe $\N$, and $\cong_L$ the isomorphism relation on $\mathrm{Mod}(L)$ (see~\cite[3.6]{Gao09}). Given a theory $T$ we let  $\mathrm{Mod}(T)$ be the subspace of all $\L$-structures which are models of $T$, and $\cong_T$ the isomorphism relation restricted to $\mathrm{Mod}(T)$. 

The equivalence relation $\cong_T$ is generally analytic, so is not covered by Silver's dichotomy. \emph{Vaught's Conjecture} asserts that a violation of CH cannot be defined in this way, that is, either $T$ has countably many countable models, up to isomorphism, or there is a perfect set of pairwise non-isomorphic models of $T$ (see~\cite[p.261]{Gao09}). 

We begin this note by showing how non-trivial virtual classes arise naturally from definable violations of the continuum hypothesis.
\begin{prop}\label{prop: VC counter unpinned}
Suppose $T$ is a counterexample to Vaught's Conjecture. That is
\begin{enumerate}
    \item $\cong_T$ has uncountably many equivalence classes;
    \item there is no perfect set of $\cong_T$-inequivalent elements.
\end{enumerate}
Then there is an unpinned stable virtual $\cong_T$-class. 
\end{prop}

First, we make some remarks about product forcing (see~\cite[p. 229]{Jec03},~\cite[VIII~$\S$1]{Kunen1980-SetTheoryIndependenceProofs}), and prove the key Lemma~\ref{lemma: perfect many classes from non-pin} towards the proof of Proposition~\ref{prop: VC counter unpinned}.

Given posets $\P,\Q$, we may force with the product poset $\P\times \Q$. In this case, a generic filter may be identified as $G\times H$, where $G, H$ and $\P, \Q$-generics respectively, and we say that $G$ and $H$ are \emph{mutually generic}. Given a poset $\P$ and a $\P$-name $\tau$, let $\tau_l$, $\tau_r$ be $\P\times\P$-names so that given a generic filter $G_l\times G_r \subset \P\times \P$, $\tau_l[G_l\times G_r] = \tau[G_l]$ and $\tau_r[G_l\times G_r] = \tau[G_r]$.

\begin{lemma}[{\cite[2.1.2]{Larson-Zapletal-Geometric-Set-Theory}}]
    Let $\P$ be a forcing poset and $\tau$ and $\P$-name so that $\P\force \tau \in X$. Then $(\P,\tau)$ is stable if and only if 
    \begin{equation*}
    \P\times \P \force \tau_l\mathrel{E}\tau_r.
\end{equation*}
\end{lemma}
\begin{proof}
    For the non-trivial direction, we assume that $\P\times \P \force \tau_l\mathrel{E}\tau_r$ and need to show that in any generic extension $V[H]$, given two filters $G_1,G_2\subset \P$ which are generic over $V$ (but not necessarily mutually generic), $\tau[G_1]\mathrel{E}\tau[G_2]$. 
     Let $G$ be $\P$-generic over $V[H]$. In this case, $G_1\times G$ and $G\times G_2$ are $\P\times\P$-generic over $V$ (see~\cite[Theorem~1.4]{Kunen1980-SetTheoryIndependenceProofs}). We conclude that 
\begin{equation*}
    \tau[G_1] \mathrel{E} \tau[G] \mathrel{E} \tau[G_2].
\end{equation*}
We remark that the latter argument was carried in the model $V[H][G]$, and we use the absoluteness of the statement $ \tau[G_1] \mathrel{E} \tau[G_2]$ to conclude that it is true in $V[H]$ as well.
\end{proof}

\begin{lemma}\label{lemma: perfect many classes from non-pin}
Let $\P$ be a forcing poset and $\tau$ and $\P$-name so that $\P\force \tau \in X$. Given $p\in \P$, let $\P\restriction p$ be the poset of all conditions stronger than $p$. Assume that there is no $p\in\P$ for which $(\P\restriction p,\tau)$ is a stable virtual $E$-class. Then there is a perfect set $Y\subset X$ of $E$-inequivalent elements. 
\end{lemma}
\begin{proof}
    By assumption, for any $p\in\P$, the condition $(p,p)\in\P\times \P$ does not force that $\tau_l \mathrel{E} \tau_r$. It follows that for any $p\in\P$ we may find $q_1,q_2$ extending $p$ so that $(q_1,q_2) \force \tau_l \not\mathrel{E} \tau_r$. We can iterate this fact to build a `binary tree of conditions'. 

    Let $\seqq{D_n}{n\in\omega}$, $\seqq{C_n}{n\in\omega}$ be sequences of dense open subsets of $\P$ and $\P\times \P$ respectively. We may recursively define conditions $p_s\in\P$ for each $s$ in the full binary tree $2^{<\omega}$ so that for each $s\in 2^{<\omega}$, 
    \begin{itemize}
        \item $p_s\in D_{|s|}$, where $|s|$ is the length of $s$,
        \item $p_{s^\frown 0}, p_{s^\frown 1}$ both extend $p_s$;
        \item $(p_{s^\frown 0}, p_{s^\frown 1})$ force that $\tau_l \not\mathrel{E} \tau_r$.
        \item and for $s\neq t \in 2^{k}$, $(p_{s}, p_{t}) \in C_{k}$.
    \end{itemize}

    A branch in the binary tree $b\in 2^\omega$ corresponds to a sequence of conditions $\seqq{p_{b\restriction n}}{n\in\omega}$.
    The idea is that this sequence of conditions decide enough information about $\tau$ to determine a unique point in $x_b\in X$. This can be achieved by a sufficiently rich family $\seqq{D_n}{n\in\omega}$. Furthermore, a sufficiently rich family $\seqq{C_n}{n\in\omega}$ will ensure that for distinct branches $b,b'$, $x_b\not\mathrel{E} x_{b'}$.

    One way to do this is as follows. Fix a `sufficiently elementary' countable model $M$ and let $\seqq{D_n}{n\in\omega}$, $\seqq{C_n}{n\in\omega}$ be an enumeration of all dense open subsets in $M$ of $\P$, $\P\times\P$ respectively. In this case, the filter $H_b$ generated by $\{p_{b\restriction n}:n<\omega\}$ will be generic over $M$ and the corresponding $x_b$ is $\tau[H_b]$. Moreover, for $b\neq b'$ we have that $H_b, H_{b'}$ are mutually generic over $M$ and there are conditions $(p,p')\in H_b\times H_{b'}$ so that $(p,p')\force \tau_l\not\mathrel{E}\tau_r$. It follows that $x_b = \tau[H_b]\not\mathrel{E}\tau[H_{b'}]= x_{b'}$. 
\end{proof}

\begin{proof}[Proof of Proposition~\ref{prop: VC counter unpinned}]
We use the fact that item (1) above is absolute, that is, true in any generic extension.
Work in a $\P = \mathrm{Col}(\omega,\R)$ generic extension. As there are uncountably many $\mathrm{Mod}(T)$-equivalence classes, and only countably many from the ground model, there is some member of $\mathrm{Mod}(T)$ which is not equivalent to any ground model member. That is, we may find a $\P$-name $\tau$ so that for any $x\in \mathrm{Mod}(T)$ in the ground model, $\P\force \tau\not\mathrel{\cong_T}\check{x}$. 
By Lemma~\ref{lemma: perfect many classes from non-pin} and item (2), there is some $p\in \P$ so that $(\P\restriction p,\tau)$ is a stable virtual $\cong_T$-class, which is not trivial by the choice of $\tau$.

The absoluteness of (1) follows from Shoenfield's Absoluteness Theorem (see~\cite[Theorem~25.20]{Jec03}) as it can be presented as a $\mathbf{\Pi}^1_2$ statement. The most obvious attempt to phrase it does not quite work: `for any sequence $x \in (\mathrm{Mod}(T))^\N$ there is $y\in \mathrm{Mod}(T)$ so that for all $n\in\N$, $y$ is not isomorphic to $x(n)$', is a $\mathbf{\Pi}^1_3$ formula. An equivalent $\mathbf{\Pi}^1_2$ statement is `for any countable list of of $\mathcal{L}_{\omega_1,\omega}$ sentences $(\psi_1,\psi_2,\dots)$ there is $y\in\mathrm{Mod}(T)$ with Scott sentence different from $\psi_i$ for each $i\in\N$'. See also~\cite[Remark~10.4]{Larson-Scott-Processes}

\end{proof}
\begin{remark}\label{remark: works for Borel ERs also}
    If $E$ is any Borel equivalence relation (not necessarily an isomorphism relation) then the obvious attempt to write `$E$ has uncountably many classes' does yield a $\mathbf{\Pi}^1_2$ statement. We therefore have the desired absoluteness as well as Proposition~\ref{prop: VC counter unpinned} for any Borel equivalence relation.
\end{remark}

\subsection{The topological Vaught's Conjecutre}
We briefly mention here that the arguments above work for the $\mathcal{L}_{\omega_1,\omega}$-Vaught's Conjecture as well as the more general Topological Vaught's Conjecture.

Given an $\L_{\omega_1,\omega}$ sentence $\phi$, let $\mathrm{Mod}(\phi)$ be the Polish space of all $\L$-structures with universe $\N$, which satisfy $\phi$, and $\cong_\phi$ the isomorphism relation on $\mathrm{Mod}(\phi)$. The $\L_{\omega_1,\omega}$-Vaught conjecture asserts that $\cong_\phi$  either has countably many equivalence classes, or else there is a perfect set of $\cong_{\phi}$-inequivalent members of $\mathrm{Mod}(\phi)$.

The isomorphism relation on models with universe $\N$ may be viewed as induced by an action of $S_\infty$, the group of all permutations of $\N$. Equipped with the point-wise convergence topology, this is a Polish group (see~\cite[Section~2.4]{Gao09}). Given a Polish group $G$ and a continuous action $a\colon G\curvearrowright X$ on a Polish space $X$, let $E_a$ be the induced \emph{orbit equivalence relation} on $X$,
\begin{equation*}
    x\mathrel{E}y\iff \exists g\in G(g\cdot x = y).
\end{equation*}
The \emph{topological Vaught conjecture} asserts that $E_a$ either has countably many equivalence classes, or else there is a perfect set of $E_a$-inequivalent members of $X$. 
Say that a group \emph{$G$ satisfies Vaught's conjecture} if this holds for any continuous action of $G$ on a Polish space.\footnote{By results of Becker and Kechris~\cite{BK96}, 'continuous action' may be replaced by 'Borel action', see~\cite[Proposition~9.5.1]{Gao09}.}

\begin{prop}\label{prop: topological VC counter unpinned}
Suppose $a\colon G\curvearrowright X$ is a counterexample to the topological Vaught conjecture. Then there is an unpinned stable virtual $E_a$-class.
\end{prop}
The proof proceeds as Proposition~\ref{prop: VC counter unpinned}, after proving the absoluteness of ``$E_a$ is a counterexample to the topological Vaught conjecture''. See~\cite[Claim~(2) on p.133]{Hjorth-Vaught-analytic-2001}.
\begin{remark}
    The Vaught's conjecture was recently refuted~\cite{AckermanFreerKnight2026} (and therefore the topological Vaught's conjecture is also refuted). The question of which theories satisfy Vaught's conjecture is still of interest. Below we deal with the question of which Polish groups satisfy Vaught's conjecture, and present the optimal results.
\end{remark}

\subsection{Pinned equivalence relations}\label{subsec: pinned ERs}
\begin{defn}
Say that $E$ is \emph{pinned} if every stable virtual $E$-class is pinned.
\end{defn}
We begin with a few simple examples. We will make use of following `mutual genericity' lemma.
\begin{lemma}\label{lemma: mutual genericity}
    If $G,H$ are mutually generic over $V$ then $V[G]\cap V[H] = V$.
\end{lemma}
Recall that if $G\times H$ is $\P\times\Q$-generic over $V$, then $G$ is $\P$-generic over $V[H]$. The lemma therefore is a corollary of the following (applied with $N = V$ and $M = V[H]$).
\begin{lem}
Suppose $N\subset M$ are transitive models of ZF, $\mathbb{P}\in N$ is a poset. If $G$ is $\mathbb{P}$-generic over $M$, then $N[G]\cap M=N$.
\end{lem}
\begin{proof}[Proof sketch]
Suppose $\tau\in N$ is a $\P$-name and $\tau[G]=X\in M$. Using an inductive argument on the rank, it suffices to assume that $X\subset N$, and conclude that $X\in N$.
Since $G$ is generic over $M$, we have $\tau[G]=X$ in $M[G]$ as well. Working in $M$, we may find $p\in\P$ forcing that $\tau=\check{X}$. Now the set $X$ can be defined in $N$ as the set of all $x$ for which $p\force \check{x}\in\tau$. The point is that for any $q\in\P$ and $x\in N$, the statement $q\force \check{x}\in\tau$ is absolute between $M$ and $N$.
\end{proof}

\begin{example}\label{example: =_R is pinned}
The equality relation on $\R$, $=_\R$, is pinned.
\end{example}
\begin{proof}
    Assume that $(\P,\tau)$ is a stable virtual $=_\R$-class. Take $G_1,G_2$ mutually $\P$-generics over $V$, and let $x = \tau[G_1]$. Then
    \begin{equation*}
        x \coloneqq \tau[G_1] = \tau[G_2] \in V[G_1]\cap V[G_2] = V.    
    \end{equation*}
    We see now that $\P\force \tau\mathrel{E}\check{x}$, and so $(\P,\tau)$ is trivial.
\end{proof}
\begin{example}\label{example: countable group action is pinned}
Let $\Gamma$ be a countable group, $a\colon \Gamma \curvearrowright X$ a Borel action, and $E = E_a$ the induced orbit equivalence relation. Then $E$ is pinned.
\end{example}
\begin{proof}
Assume that $(\P,\tau)$ is a stable virtual $E$-class. Take $G_1,G_2$ mutually $\P$-generics over $V$. Then
\begin{equation*}
        A \coloneqq [\tau[G_1]]_E = [\tau[G_2]]_E \in V[G_1]\cap V[G_2] = V.
\end{equation*}
In this calculation we used the fact that, as $\Gamma$ is a countable group, the orbit $[\tau[G_1]]_E = \Gamma\cdot \tau[G_1]$ is the same whether calculated in $V[G_1]$ or $V[G_1\times G_2]$. Fix some $x\in A$. Now $x\in V$ (since $A\in V$), and $\P\force \tau\mathrel{E} \check{x}$.
\end{proof}
\begin{example}\label{example: product of countables is pinned}
 Let $\Gamma_n$, $n\in\N$, be countable groups, $a_n\colon \Gamma_n\curvearrowright X_n$ Borel actions. Consider the pointwise product action $a\colon \prod_{n\in\N}\Gamma_n\curvearrowright\prod_{n\in\N}X_n$, and let $E = E_a$ be the induced orbit equivalence relation on $\prod_{n\in\N}X_n$. Then $E$ is pinned.   
\end{example}
\begin{proof}
Let $(\P,\tau)$ be a stable virtual $E$-class. Fix $G_1,G_2$ mutually $\P$-generics over $V$. Let $\tau[G_i]_n\in X_n$ be the $n$'th coordinate of the sequence $\tau[G_i]$. Since $\tau[G_1]\mathrel{E}\tau[G_2]$, we have that $\tau[G_1]_n$, $\tau[G_2]_n$ are in the same orbit of the action $a_n$.
Define
\begin{equation*}
A_n \coloneqq \Gamma_n\cdot \tau[G_1]_n = \Gamma_n\cdot \tau[G_2]_n.
\end{equation*} 
Then
\begin{equation*}
    A \coloneqq \seqq{A_n}{n\in\N} \in V[G_1]\cap V[G_2] = V.
\end{equation*}
Working in $V$, fix a sequence $x \in \prod_n{A_n}$. Then $\P\force \tau \mathrel{E} \check{x}$.
\end{proof}

We have seen in Example~\ref{example: nontrivial pins of E-omega1} that $E_{\omega_1}$ is not pinned. The most central example of an unpinned \emph{Borel} equivalence relation is the following. 
\begin{example}\label{example: unpinned Sinfty action}
Consider the natural action $a\colon S_\infty\curvearrowright \R^\N$, defined by $g\cdot x = x\circ g^{-1}$. Let $E = E_a$ be the induced orbit equivalence relation on $\R^\N$. Then $E$ is not pinned.
\end{example}
\begin{proof}
    Let $\P = \mathrm{Col}(\omega,\R)$, and let $\tau$ be a $\P$-name which is forced to be a member of $\R^\N$ enumerating the ground model reals. Working in a generic extension, if $G_1,G_2$ are $\P$-generics over $V$, then $\tau[G_1],\tau[G_2]$ are two enumerations of the same set, so there is a permutation $g\in S_\infty$ so that $\tau[G_1] \circ g = \tau[G_2]$. Therefore $(\P,\tau)$ is a stable virtual $E$-class. For any $x\in \R^\N$ in the ground model, a countable set of reals, it is forced that $\set{x_n}{n\in\N}$ is a strict subset of $\set{\tau_n}{n\in\N}$, and so $\tau\not \mathrel{E} \check{x}$. So $(\P,\tau)$ is not trivial.
\end{proof}
A Polish group $G$ is \emph{CLI} if it \emph{admits a complete left invariant metric}. See \cite[Chapter~2]{Gao09} for a thorough discussion on CLI Polish groups. We mention here that:
\begin{itemize}
    \item $G$ is CLI if and only if it admits a complete \emph{right} invariant metric;
    \item any abelian Polish group is CLI;
    \item given countable groups $\Gamma_n$, $n\in\N$, the product group $\prod_{n\in\N}\Gamma_n$ is CLI.
    \item the group $S_\infty$ is not CLI.
\end{itemize}
A big success towards the topological approach to Vaught's Conjecture is a theorem of Sami~\cite{Sami_1994} that all abelian Polish groups satisfy Vaught's Conjecture. This was strengthened by Becker, who proved that all CLI groups satisfy Vaught's conjecture (see~\cite[Theorem~9.5.2]{Gao09}). Becker's result follows from the following theorem, together with Proposition~\ref{prop: topological VC counter unpinned}. 
\begin{theorem}[Hjorth~\cite{Hjorth-orbit-cardinals-1999}, see~{\cite[17.4]{Kano08}}]\label{thm: cli actions pinned}
    Let $G$ be a CLI Polish group, $a\colon G\curvearrowright X$ a continuous action. Then $E_a$ is pinned.
\end{theorem}
\begin{cor}[Becker]
    Every CLI group satisfies the Vaught conjecture.
\end{cor}
\begin{proof}[Proof of Theorem~\ref{thm: cli actions pinned}]
    Fix a complete right invariant metric $d$ for $G$ and denote the identity of $G$ by $e$. Let $(\P,\tau)$ be a stable virtual $E$-class. We will construct, in $V$, the following objects.
    \begin{itemize}
        \item A descending sequence of closed subsets of $X$, $C_0 \supseteq C_1 \supseteq \dots$ with diameters converging to 0;
        \item a descending sequence of conditions in $\P$, $p_0 \geq p_1 \geq \dots$ so that
        \begin{enumerate}
            \item $p_n$ forces (w.r.t. $\P$) $\tau\in C_n$;
            \item $(p_n,p_n)$ forces (w.r.t. $\P\times\P$) that there is $g\in G$ with $d(g,e) < \frac{1}{2^{n}}$ so that $g\cdot \tau_l = \tau_r$.
        \end{enumerate}
    \end{itemize}
Given these, let $x\in X$ be the unique point in the intersection $\bigcap_{n}C_n$. 
    \begin{claim}
        $\P \force \tau \mathrel{E} \check{x}$.
    \end{claim}
    \begin{proof}
        Since $(\P,\tau)$ is a stable virtual class, it suffices to prove that $p_0\force \tau\mathrel{E} \check{x}$. Fix a $\P$-generic $H$ over $V$ which contains $p_0$. We need to show that $\tau[H]\mathrel{E} x$, that is, we need to find $g\in G$ (in $V[H]$) so that $g\cdot \tau[H] = x$.  By absoluteness of the statement `$\tau[H]\mathrel{E}x$', it suffices to show this in a further generic extension.

        We force further\footnote{A naive hope would be to find a generic filter $H$ so that $p_n\in H$ for all $n$, which would imply that $\tau[H] = x$. This is not generally possible.}, to find a sequence $H_1, H_2, \dots$ of $\P$-generic filters over $V$ so that, letting $H = H_0$,
        \begin{itemize}
            \item $p_n \in H_n$ and
            \item $H_{n-1},H_n$ are mutually generics over $V$.
        \end{itemize}
       Let $y_n = \tau[H_n]$. Notice that $y_n\in C_n$, and so $\lim_{n\to\infty}y_n = x$. For $n\in \N$, we have that $(p_n,p_n) \in H_n\times H_{n+1}$, and so there is $g_n\in G$ with $d(g_n,e) < \frac{1}{2^{n}}$ so that $g_n\cdot y_n = y_{n+1}$. We now have that
       \begin{equation*}
           g_n \dots g_0\cdot y_0 = y_{n+1} \lto_{n\to\infty} x.
       \end{equation*}
       We will show that there is a limit $\lim_{n\to\infty}g_n \dots g_0 = g\in G$. In this case, $g\cdot y_0 = x$, concluding the proof of the claim. For the existence of the limit, we see that the sequence $\seqq{g_n \dots g_0}{n\in\N}$ is Cauchy, as
       \begin{equation*}
           d(g_{n+1}\cdot g_n \dots g_0, g_n \dots g_0) = d(g_{n+1},e) < \frac{1}{2^{n+1}}.
       \end{equation*}
    \end{proof}
    We note that the equality in the last equation is the only place in the proof of the claim where the invariance of $d$ is used. 
    We now proceed to describe the recursive construction. Given $p_n$ and $C_n$, first we find a closed ball $B$ of radius $<\frac{1}{2^n}$ and an extension $q$ of $p_n$ forcing that $\tau\in B$, and set $C_{n+1} = C_n \cap B$. Then, we extend $q$ to a condition $p_{n+1}$ satisfying condition (2). The following two lemmas show that this is possible.
    \begin{lemma}
        For any $p\in\P$ and $\epsilon > 0$ there is an extension $q\leq p$ and a ball $B$ of radius $\leq\epsilon$ so that $q\force \tau \in B$. 
    \end{lemma}
    \begin{proof}
        Fix a dense open subset of $X$, $D\subset X$ in the ground model. Let $H\subset \P$ be a generic filter containing $p$. Find $d\in D$ so that the distance between $\tau[H]$ and $d$ is $< \epsilon/2$ and let $B$ be the $\epsilon/2$-ball around $d$. Since $\tau[H]\in B$, there is some condition in $H$, extending $p$, forcing that $\tau\in B$.
    \end{proof}
    \begin{lemma}[{\cite[Lemma~17.4.1]{Kano08}}]
        For any $p\in\P$ and $\epsilon > 0$ there is an extension $q\leq p$ so that $(q,q)$ forces that there is $g\in G$ with $d(g,e) < \epsilon$ so that $g\cdot \tau_l = \tau_r$.
    \end{lemma}
    \begin{proof}
        Fix $p$ and $\epsilon$, and assume for contradiction that no such $q$ exists. Then for any $q$ extending $p$ there are extensions $q_1,q_2$ of $q$ so that $(q_1,q_2)$ forces that:
        \begin{center}
            $(\star)$         for any $g$, if $g\cdot \tau_l = \tau_r$ then $d(g,e)\geq \epsilon$.
        \end{center}
        Fix a sufficiently elementary countable elementary model $M$, and let $\seqq{D_n}{n\in\omega}$, $\seqq{C_n}{n\in\omega}$ enumerating all dense open subset in $M$ of $\P$, $\P\times\P$, respectively.
        We may now construct a binary tree of conditions $\set{p_s}{s\in 2^{<\omega}}$, as in Lemma~\ref{lemma: perfect many classes from non-pin}, with $p_\emptyset = p$.

        Any branch $b\in 2^\omega$ corresponds to a $\P$-generic filter $H_b = \set{p_{b\restriction n}}{n<\omega}$ over $M$, and therefore to a point $x_b = \tau[H_b] \in X$. Moreover, for distinct $b,b'\in 2^\omega$, $H_b\times H_{b'}$ is $\P\times\P$-generic over $M$, containing some condition forcing $(\star)$. Note that $x_b\mathrel{E}x_{b'}$, since $(\P,\tau)$ is a stable virtual class.
        
        Fix $b_0\in 2^\omega$. For $b\in2^\omega$, fix $g_{b_0,b}\in G$ so that $g_{b_0,b}\cdot x_{b_0} = x_{b}$. For any $b,b'\neq b_0$,
        \begin{equation*}
            g_{b_0,b'}\cdot g_{b_0,b}^{-1} \cdot x_b = x_{b'},
        \end{equation*}
        and so by $(\star)$ and right invariance
        \begin{equation*}
        d(g_{b_0,b'}, g_{b_0,b}) = d( g_{b_0,b'}\cdot g_{b_0,b}^{-1},e) \geq \epsilon.
        \end{equation*}
        We conclude that $\set{g_{b_0,b}}{b_0\neq b\in 2^\omega}$ is an uncountable $\epsilon$-separated family of members of $G$, a contradiction to $G$ being separable.
    \end{proof}
\end{proof}

A reversal to Theorem~\ref{thm: cli actions pinned} was proven by Thompson~\cite{Thompson-2006}, showing that a non-CLI Polish group must have some action inducing an unpinned equivalence relation (see also~\cite{Shani-unpinned-actions} for a proof). Thus we have the following characterization of CLI groups in terms of virtual classes.
\begin{thm}[Hjorth - Thompson]\label{theorem: Hjorth-Thompson}
Let $G$ be a Polish group. The following are equivalent.
\begin{enumerate}
    \item $G$ is CLI;
    \item any stable virtual equivalence class for an orbit equivalence relation induced by $G$ is trivial.
\end{enumerate}
\end{thm}

\subsection{Final remarks}
The above proof of Vaught's conjecture for CLI groups follows the arguments in~\cite{Hjorth-Vaught-analytic-2001}. An ultimate extension of the above discussion is the following theorem of Hjorth.
\begin{theorem}[Hjorth~\cite{Hjorth-Vaught-analytic-2001}]\label{thm: hjorth TVC}
    Suppose $E = E_a$ is a counterexample to the topological Vaught conjecture, $a\colon G\curvearrowright X$. Then there is a closed subgroup $G'$ of $G$ and a continuous homomorphism from $G'$ onto $S_\infty$.
\end{theorem}
We remark that Theorem~\ref{thm: hjorth TVC} is in fact an 'if and only if' result. This follows from results of Mackey and Hjorth (see~\cite[2.5.2, 2.5.3]{Gao09}), and since Vaught's conjecture fails for $S_\infty$~\cite{AckermanFreerKnight2026}. Hjorth showed that this is also a characterization of groups for which the topological Vaught's conjecture fails on analytic sets. 
We do not reproduce the proof here, but mention that it relies heavily on the existence of many inequivalent stable virtual equivalence classes, Corollary~\ref{cor: VC counter unbdd kappa} below.


\section{Different virtual classes}\label{section: different virtual classes}
So far we focused on whether unpinned stable virtual classes exist or not. Next, following~\cite{Larson-Zapletal-Geometric-Set-Theory}, we study the space of all stable virtual classes: \emph{the virtual realm}.

\begin{defn}[Larson-Zapletal~{\cite[2.1.4]{Larson-Zapletal-Geometric-Set-Theory}}] Let $(\P,\tau)$ and $(\Q,\sigma)$ be stable virtual $E$-classes. Assume further that in any generic extension, given two filters $G\subset\P$, $H\subset\Q$ which are generic over the ground model
\begin{equation*}
    \tau[G]\mathrel{E}\sigma[H].
\end{equation*}
In this case say that $(\P,\tau)$ and $(\Q,\sigma)$ are \emph{$E$-equivalent}\footnote{In~\cite{Larson-Zapletal-Geometric-Set-Theory} the extension of $E$ to virtual classes is denoted by $\bar{E}$. Furthermore, there the pairs $(\P,\tau)$ are called \emph{pins}, and a \emph{virtual $E$-class} refers to the $\bar{E}$-equivalence class of $(\P,\tau)$.}, denoted $(\P,\tau)\mathrel{E}(\Q,\sigma)$.

A product forcing argument shows that $(\P,\tau)\mathrel{E}(\Q,\sigma)$ if and only if 
\begin{equation*}
    \P\times\Q\force \tau\mathrel{E}\sigma,
\end{equation*}
where we identify $\tau,\sigma$ with the corresponding $\P\times\Q$-names which interpret the left and right generics, respectively. See~\cite[2.1.5]{Larson-Zapletal-Geometric-Set-Theory}.
\end{defn}
\begin{example}
    If $(\P,\tau)$ is pinned, $x\in X$ in the ground model is such that $\P\force \tau\mathrel{E}\check{x}$, then $(\P,\tau)\mathrel{E}(\Q,\check{x})$, where $\Q$ is the trivial (or any) forcing.
\end{example}
\begin{example}
    In Example~\ref{example: nontrivial pins of E-omega1}, $(\P_\alpha,\tau_\alpha), (\P_\beta,\tau_\beta)$ are not equivalent for $\alpha\neq\beta$. On the other hand, if $\P = \mathrm{Col}(\omega,\R)$, and $\tau$ is a $\P$-name for linear order of $\N$ whose order type is $\omega_1$ of the ground model, then $(\P_{\omega_1},\tau_{\omega_1})\mathrel{E_{\omega_1}}(\P,\tau)$.
\end{example}

We now revisit Proposition~\ref{prop: VC counter unpinned}. By collapsing more and more, we may get many different virtual classes, similar to Example~\ref{example: nontrivial pins of E-omega1}. 

\begin{lemma}\label{lemma: non set many pins to VC counter}
Suppose $E = E_a$ is a counterexample to the topological Vaught conjecture. Let $\mathcal{S}$ be a set of stable virtual $E$-classes. Then there is a stable virtual $E$-class $(\P,\tau)$ which is not equivalent to any $(\Q,\sigma)\in \mathcal{S}$.    
\end{lemma}
\begin{proof}
    Fix a cardinal $\kappa$ larger than $|\mathcal{S}|$ and $|\mathcal{P}(\Q)|$ for any $\Q\in\mathcal{S}$, and let $\P = \mathrm{Col}(\omega,\kappa)$.
    Working in a $\P$-generic extension, for each $(\Q,\sigma)\in\mathcal{S}$ we may find a filter $G_{(\Q,\sigma)}\subset \Q$ which is generic over the ground model. Since $E$ has uncountably many classes, in the generic extension, we may find $x\in X$ so that $x\not\mathrel{E}\sigma[G_{(\Q,\sigma)}]$ for any $(\Q,\sigma)\in\mathcal{S}$.

    In the ground model, we may find a name $\tau$ so that 
    \begin{equation*}
        \P\force \tau\not\mathrel{E} \sigma[\dot{G}_{(\Q,\sigma)}],
    \end{equation*}
    where, for $(\Q,\sigma)\in\mathcal{S}$, $\dot{G}_{(\Q,\sigma)}$ is a $\P$-name for a filter in $\Q$ generic over the ground model. It follows that $\P\times \Q\force \tau\not\mathrel{E}\sigma$. Finally, as in Proposition~\ref{prop: VC counter unpinned}, there must be some $p\in\P$ so that $(\P\restriction p,\tau)$ is a stable virtual class. $(\P\restriction p,\tau)$ is not equivalent to any $(\Q,\sigma)$ from $\mathcal{S}$, as required.
\end{proof}
Given a virtual $E$-class $(\P,\tau)$, say that $\P$ is the \emph{support} of $(\P,\tau)$.
\begin{defn}[{\cite[2.5.1]{Larson-Zapletal-Geometric-Set-Theory}}]
Define $\kappa(E)$ to be the smallest cardinal $\kappa$ so that every stable virtual $E$-class is equivalent to one supported by a poset of cardinality $<\kappa$. If no such $\kappa$ exists, $\kappa(E)=\infty$. $\kappa(E)$ is called the \emph{pinned cardinal} of $E$.
\end{defn}
We may rephrase Lemma~\ref{lemma: non set many pins to VC counter} as follows.
\begin{cor}\label{cor: VC counter unbdd kappa}
If $E = E_a$ is a counterexample to the topological Vaught conjecture, then $\kappa(E)=\infty$.    
\end{cor}
For Borel equivalence relations, the pinned cardinal is bounded.
\begin{theorem}[{\cite[2.5.6]{Larson-Zapletal-Geometric-Set-Theory}}]\label{theorem: borel ER bdd kappa}
For a Borel equivalence relation $E$, $\kappa(E) < \beth_{\omega_1}$. 
\end{theorem}
Together with Proposition~\ref{prop: topological VC counter unpinned}, we recover a corollary of Silver's dichotomy.
\begin{cor}
If $E$ is a Borel orbit equivalence relation, then $E$ satisfies Vaught's conjecture.
\end{cor}
Note that this works for any Borel, not just isomorphism, equivalence relations. See Remark~\ref{remark: works for Borel ERs also}.
Theorem~\ref{theorem: borel ER bdd kappa} is a consequence of the following `Stern's absoluteness principle'.

\begin{theorem}[Corollary of Stern~\cite{Stern-Lusin-cont-prob-1984}\footnote{A proof is also given in~\cite{Hjorth-1998-Absoluteness-principle}. A new proof is given in~\cite{Shani2026SternAbsolutness}, where the code $B$ is constructed directly and definably from $(\P,\tau)$.}]\label{thm: sterns absoluteness simplified}
Suppose $E$ is a Borel equivalence relation and $(\P,\tau)$ a stable virtual $E$-class. Then there is a $\kappa$-Borel code $B$, for  $\kappa<\beth_{\omega_1}$, so that in any further generic extension, for any $x$, 
\begin{equation*}
    \P\force x \mathrel{E} \tau \iff x\in B.
\end{equation*}
\end{theorem}
$\kappa$-Borel codes are analogous to codes for Borel sets, where we allow $\kappa$-sized unions and intersections, rather than only countable. See~\cite{Stern-Lusin-cont-prob-1984}. The statement $`x\in B'$ here means `$x$ is in the set coded by $B$'. One key point is that after collapsing $\kappa$ to be countable, a $\kappa$-Borel code naturally becomes a standard code for a Borel set. 
\begin{proof}[Proof of Theorem~\ref{theorem: borel ER bdd kappa}.]
Let $E$ be a Borel equivalence relation and $(\P,\tau)$ a stable virtual $E$-class. Fix a $\kappa$-Borel code $B$ as in Theorem~\ref{thm: sterns absoluteness simplified}. We show that $(\P,\tau)$ is equivalent to a virtual class supported by the poset $\mathrm{Col}(\omega,\kappa)$.

Fix $G\subset\col(\omega,\kappa)$ generic over $V$. In $V[G]$, $B$ is a code for a Borel set. The idea is that this Borel set is precisely the equivalence class $[\tau]_E$ (though we cannot formally realize $\tau$ in this model). First, let us show that $B$ codes a non-empty set in $V[G]$. 
Let $H\subset \P$ be generic over $V[G]$. We claim that $\tau[H]\in B$. By the property of $B$, we need to show that, in $V[G][H]$, $\P$ forces that $\tau[H] \mathrel{E} \tau$. This is true since $(\P,\tau)$ is a stable virtual class.
Note that, for a code $B$ for a Borel set, the statement `$B$ codes a non-empty set' is absolute for generic extensions. We conclude that $B$ codes a non-empty set in $V[G]$ as well. 

Finally, let $\sigma$ be $\mathrm{Col}(\omega,\kappa)$-name forced to be in the set coded by $B$. Then $(\P,\tau)$ is equivalent to $(\mathrm{Col}(\omega,\kappa),\sigma)$.
\end{proof}

\section{Virtual classes for isomorphism relations}
Let us focus on isomorphism relations for countable structures: $\cong_\phi$ on $\mathrm{Mod}(\phi)$ where $\phi$ is an $\L_{\omega_1,\omega}$ sentence (or a countable first order theory). These are the orbit equivalence relations which are induced by $S_\infty$. Much of the early work on analytic equivalence relations was focused on isomorphism relations, and is deeply connected to model theory.

\begin{example}
    Let $\mathcal{M}$ be an $\mathcal{L}$-structure, on some domain $M$. Let $\P_\mathcal{M} = \mathrm{Col}(\omega,M)$ and let $\tau_\mathcal{M}$ be a $\P_\mathcal{M}$-name for a structure on $\N$ isomorphic to $\mathcal{M}$. Then $(\P_\mathcal{M},\tau_\mathcal{M})$ is a stable virtual $\cong_\mathcal{L}$-equivalence class.
\end{example}
If the set $M$ is countable, we may find $x\in \mathrm{Mod}(\mathcal{L})$ which is isomorphic to $\mathcal{M}$, and therefore $(\P_\mathcal{M},\tau_\mathcal{M})$ is pinned. The converse is not necessarily true. Let $\mathcal{L}$ be $\{=\}$ and $M$ some uncountable set. Then $(\P_\mathcal{M},\tau_\mathcal{M})$ is pinned, as $\tau$ is forced to be isomorphic to the structure $\N$.
\begin{example}
In the language of linear orders, the stable virtual classes from Example~\ref{example: nontrivial pins of E-omega1} are of the form $(\P_\mathcal{M},\tau_\mathcal{M})$ where $\mathcal{M} = (\alpha,\in)$, for an ordinal $\alpha$. For uncountable $\alpha$, $(\P_\mathcal{M},\tau_\mathcal{M})$ is unpinned.  
\end{example}
\begin{example}\label{example: iso unary predicates}
    Let $\mathcal{L} = \set{U_n}{n\in\N}$, where each $U_n$ is an unary predicate. Given a subset $A\subset 2^\N$, consider the structure $\mathcal{M}(A)$ with domain $A$ so that $\mathcal{M}(A)\models U_n(x) \iff x(n)=1$. Then $(\P_{\mathcal{M}(A)},\tau_{\mathcal{M}(A)})$ is a stable virtual $\cong_\mathcal{L}$-class, which is pinned if and only if $A$ is countable.

    An $\mathcal{L}$-structure $\mathcal{M}$ with universe $\N$ may be identified with a sequence $x\in (2^\N)^\N$, where $x(n)(m)=1\iff \mathcal{M}\models U_m(n)$. The isomorphism relation $\cong_{\mathcal{L}}$ is induced by the natural $S_\infty$ action on $(2^\N)^\N$, permuting the indices, which is identified with Example~\ref{example: unpinned Sinfty action}.    
\end{example}
\begin{defn}[see~{\cite{Ulrich-Rast-Laskowski-2017}}]
    Let $(\P,\tau)$ be a stable virtual $\cong_\mathcal{L}$-class. Say that $(\P,\tau)$ is \emph{grounded} if there is some (possibly uncountable) model $\mathcal{M}$ (in the ground model) so that 
    \begin{equation*}
        \P\force \tau \cong \mathcal{M}.
    \end{equation*}
    Note that in this case $(\P,\tau)$ and $(\P_\mathcal{M},\tau_\mathcal{M})$ are $\cong_{\mathcal{L}}$-equivalent. Say that an equivalence relation $E$ is \emph{grounded} if every stable virtual $E$-class is grounded.
\end{defn}
Note that a pinned equivalence relation is grounded.
\begin{example}
    In Example~\ref{example: iso unary predicates}, it can be shown that for any stable virtual $\cong_{\mathcal{L}}$-class $(\P,\tau)$, there is a set $A\subset 2^\N$ so that $\P\force \tau \simeq \mathcal{M}(A)$. So $\cong_{\mathcal{L}}$ is grounded.

    In Example~\ref{example: nontrivial pins of E-omega1} it can be shown that for any stable virtual $E_{\omega_1}$-class $(\P,\tau)$, either $\tau$ is forced to be ill-founded, or there is an ordinal $\alpha$ so that $\P\force \tau\simeq (\alpha,\in)$. So $E_{\omega_1}$ is grounded. More generally, isomorphism relations for rigid structures are grounded~\cite[2.4.5]{Larson-Zapletal-Geometric-Set-Theory}.
\end{example}
More subtle instances of grounded isomorphism relations are given in \cite{Ulrich-Rast-Laskowski-2017}, such as the isomorphism relations for the theories $\mathrm{REF}(\mathrm{bin})$ and $\mathrm{REF}(\mathrm{inf})$.

\subsection{Supports for ungrounded equivalence relations}

For a given equivalence relation $E$, one can ask what kind of posets $\P$ support an unpinned stable virtual equivalence class. See~\cite[Section~2.6]{Larson-Zapletal-Geometric-Set-Theory} for a more detailed discussion. One result is that for orbit equivalence relations such supporting poset must collapse.
\begin{thm}[{\cite[2.6.6]{Larson-Zapletal-Geometric-Set-Theory}}]\label{thm: orbit er support must collapse}
    If $(\P,\tau)$ is an unpinned stable virtual $E_a$-class, for an orbit equivalence relation $E_a$, then $\P$ collapses $\aleph_1$ to be countable.
\end{thm}

The following question was raised in earlier versions of~\cite{Larson-Zapletal-Geometric-Set-Theory}: for an isomorphism relation, must every stable virtual class be equivalent to $(\P_{\mathcal{M}},\tau_{\mathcal{M}})$ for some $\mathcal{M}$. That is, is every isomorphism relation grounded. The answer is negative, as shown by Kaplan and Shelah~\cite{Kaplan-Shelah-2016}. They did provide a positive answer for stable virtual classes whose support does not collapse ``too much''. (By Theorem~\ref{thm: orbit er support must collapse}, a support $\P$ for an ungrounded stable virtual isomorphism class must collapse $\aleph_1$.)

\begin{theorem}[{\cite[Corollary~4.3]{Kaplan-Shelah-2016}}]\label{thm: not grounded collapses aleph2}
    Let $(\P,\tau)$ be a stable virtual class for an isomorphism relation. If $(\P,\tau)$ is not grounded, then $\P$ collapses $\aleph_2$ to be countable.
\end{theorem}
The proof goes through a translation between the question of a stable virtual isomorphism class being grounded and the following question: let $T$ be a first order theory with dense isolated types, must $T$ have an atomic model. The answer is positive if $|T|\leq \aleph_1$. This was proven in the 1970s independently by Knight, Kueker, and Shelah (see~\cite[Proposition~4.2]{Kaplan-Shelah-2016}). Laskowski and Shelah~\cite{Laskowski-Shelah-1993} constructed a theory of size $\aleph_2$ with dense isolated types but no atomic model.

We skip the proof of Theorem~\ref{thm: not grounded collapses aleph2} here. Instead we present below several applications. The theorem will be applied in the following form.
\begin{cor}\label{cor: col aleph1 virt class is grounded}
    If $(\mathrm{Col}(\omega,\omega_1),\tau)$ is a stable virtual isomorphism class then there is a structure $M$ (of size $\leq\aleph_1$) so that $\mathrm{Col}(\omega,\omega_1)\force \tau \cong \check{M}$.
\end{cor}

\subsection{Harrington's theorem}
Going back to Vaught's conjecture, we recover the following theorem due to Harrington. See also~\cite{Larson-Scott-Processes} and~\cite{Knight-Montalban-Schweber}.
\begin{theorem}[Harrington]
    Suppose $\cong_\phi$ is a counterexample to the $\mathcal{L}_{\omega_1,\omega}$-Vaught conjecture. Then $\phi$ has models of size $\aleph_1$ with arbitrary high Scott rank below $\omega_2$.
\end{theorem}
\begin{proof}
    Fix an ordinal $\alpha<\omega_2$. Let $\mathcal{P} = \mathrm{Col}(\omega,\omega_1)$. We repeat the arguments from Proposition~\ref{prop: VC counter unpinned}, relying on the absoluteness of the statements involved.

    In a $\P$-generic extension, $\alpha$ is countable, and $\phi$ has uncountably many models up to isomorphism, so we may find one with Scott rank greater than $\alpha$. Let $\tau$ be a $\P$-name for such model. By Lemma~\ref{lemma: perfect many classes from non-pin}, there is some $p\in\P$ so that $(\P\restriction p,\tau)$ is a stable virtual $\cong_\phi$-class. 

    By Theorem~\ref{thm: not grounded collapses aleph2}, $(\P\restriction p,\tau)$ is grounded, so there is a structure $\mathcal{M}$ so that $p\force \tau\simeq \mathcal{M}$. As $\mathcal{M}$ is forced to be countable by $\P$, then $|\mathcal{M}|\leq \aleph_1$. Finally, the Scott rank of $\mathcal{M}$ is greater than $\alpha$ after forcing with $\P$, and therefore also in the ground model.
\end{proof}

\subsection{Scott sets and models of PA}
Given a model M of Peano Arithmetic, seen as an end extension of the standard model, its \emph{standard system} $\mathrm{SSy}(M)$ is the collection of sets of the form $Y\cap \N$ where $Y$ is definable in $M$ (with parameters). The standard system of a model of PA always satisfies the following properties.
\begin{defn}
    A set $S\subset\mathcal{P}(\N)$ is a \emph{Scott set} if
    \begin{itemize}
        \item If $A\in S$ and $B$ is Turing reducible to $A$ then $B\in S$;
        \item $S$ is a Boolean algebra;
        \item If $T\in S$ codes an infinite binary tree then there is $b\in S$ coding an infinite branch of $T$.
    \end{itemize}
\end{defn}
It is an open question whether any Scott set can be realized as the standard system of a model of PA. For countable sets, Scott proved that it is the case.
\begin{thm}[Scott]\label{thm: Scott - ctbl Scott problem}
    Any countable Scott set can be realized as the standard system of a model of PA.
\end{thm}
Knight and Nadel extended the result to sets of size $\aleph_1$.
\begin{thm}[Knight and Nadel~{\cite{Knight-Nadel-1982-models-of-PA}}]\label{thm: Knight Nadel - aleph1 Scott problem}
    Any Scott set of size $\aleph_1$ can be realized as the standard system of a model of PA.
\end{thm}
See \cite{Gitman-2008-Scott-Problem} for more background on this problem, and results beyond $\aleph_1$. Here we provide a quick proof of Knight and Nadel's theorem, using Scott's theorem and Theorem~\ref{thm: not grounded collapses aleph2}. First, we introduce a related question.

Fix a countable language. Fix a recursive coding of formulas as natural numbers. We therefore identify theories and types as subsets of $\N$. Similarly, via a fixed recursive coding of binary sequences, we may identify binary trees as subsets of $\N$.
\begin{defn}
    Given a Scott set $S$, say that a model $M$ is \emph{$S$-saturated} if
    \begin{itemize}
        \item For any $a_1,\dots,a_n\in M$, $\mathrm{tp}(a_1,\dots,a_n)\in S$;
        \item For any $a_1,\dots,a_n\in M$ and any type $p(x,y_1,\dots,y_n)\in S$, if $p(x,a_1,\dots,a_n)$ is finitely satisfiable in $M$ then it is realized in $M$.
    \end{itemize}
\end{defn}
\begin{fact}
Given a Scott set $S$ and an $S$-saturated model $M$ of PA, the standard system of $M$ is precisely $S$.    
\end{fact}
Scott's Theorem~\ref{thm: Scott - ctbl Scott problem} follows from the following.
\begin{thm}[Scott, see~{\cite{Wilmers-minimaly-saturated-1980}}]\label{thm: existence of S-sat ctbl model}
    If $S$ is a countable Scott set and $T$ is a first order theory coded in $S$, then there is an $S$-saturated model of $T$. 
\end{thm}
This immediately extends to size $\aleph_1$, using Theorem~\ref{thm: not grounded collapses aleph2}.
\begin{thm}\label{thm: exist saturated size aleph1}
    If $S$ is a Scott set of size $\leq\aleph_1$ and $T$ is a complete first order theory coded in $S$, then there is an $S$-saturated model of $T$. 
\end{thm}
\begin{proof}
We will use the fact that a countable $S$-saturated model for a complete theory is unique up to isomorphism. This is because $S$-saturated models are $\omega$-homogeneous.
Let $\P = \mathrm{Col}(\omega,\omega_1)$. Since $S$ is a countable Scott set after forcing with $\P$, there is a $\P$-name $\tau$ for a countable $S$-saturated model of $T$. It follows that $(\P,\tau)$ is a stable virtual isomorphism class. By Theorem~\ref{thm: not grounded collapses aleph2}, there is a model $M$ so that $\P\force \tau \cong M$. Now $M$ is the desired $S$-saturated model of $T$.   
\end{proof}
Theorem~\ref{thm: exist saturated size aleph1} was proved in the context of models of PA by Knight and Nadel~\cite{Knight-Nadel-1982-expansions-and-turing}. Note that if $T$ is PA, the theorem produces a model of PA whose standard system is $S$, concluding the proof of Theorem~\ref{thm: Knight Nadel - aleph1 Scott problem}.

\section{Borel reducibility}\label{section: Borel reducibility}
Given equivalence relations $E$ and $F$ on Polish spaces $X$ and $Y$, say that $E$ is \emph{Borel reducible} to $F$, denoted ${E}\leq_B{F}$, if there is a Borel measurable $f\colon X\to Y$ so that
\begin{equation*}
    x_1\mathrel{E}x_2 \iff f(x_1)\mathrel{F}f(x_2), \textrm{ for any }x_1,x_2\in X.
\end{equation*}
In this case, $f$ induces a well defined injective map on the quotient spaces $X/E\hookrightarrow Y/F$. So `${E}\leq_B{F}$' is often thought of as `the ``Borel cardinality'' of $X/E$ is less than or equal to the ``Borel cardinality'' of $Y/F$'.

For an equivalence relation $E$ so that all $E$-classes are Borel (this includes all Borel equivalence relations and all orbit equivalence relations), the statement `$E$ has countably many equivalence classes' is equivalent to `${E}\leq_B{=_\N}$', where $=_\N$ is the equality relation on $\N$. The statement `$E$ has perfectly many classes' is equivalent to `${=_\R}\leq_B{E}$'. The study of Borel reducibility can therefore be seen as an extension of the study of cardinalities of quotients of Polish spaces, beyond questions about the continuum hypothesis.

For an introduction to Borel reducibility, the reader is referred to the books \cite{Gao09,Kano08}, as well as the surveys \cite{MottoRos-Survey21,Foreman-Borel-reduction,kechris_tucker-drob_2012,Hjorth-Kechris-recent-developments-2001,Kechris-new-directions-1999}. Here we focus on applications of virtual classes to Borel reducibility.

\begin{lemma}\label{lemma: homomorphism respects virtual classes}
    Let $E$ and $F$ be analytic equivalence relations on Polish spaces $X$ and $Y$ respectively. Assume that $f\colon X \to Y$ is a Borel reduction of $E$ to $F$. Let $(\P,\tau)$ be a stable virtual $E$-class. Let $\sigma$ be a $\P$-name forced to be equal to $f(\tau)$. Then $(\P,\sigma)$ is a stable virtual $F$-class. Moreover, $(\P,\tau)$ is pinned if and only if $(\P,\sigma)$ is pinned.
\end{lemma}
\begin{proof}
    That $(\P,\sigma$) is a stable virtual class follows as $\tau_l\mathrel{E} \tau_r \implies f(\tau_l)\mathrel{F} f(\tau_r)$. Assume first that $(\P,\tau)$ is pinned, that is, there is some $x\in X$ so that $\P\force \tau \mathrel{E} \check{x}$. It follows that $\P \force \sigma\mathrel{F} \check{f(x)}$, and so $(\P,\sigma)$ is pinned.
    
    Next, assume $(\P,\sigma)$ is pinned, that is, there is some $y\in Y$ so that $\P\force f(\tau) \mathrel{F} y$. We want to find some $x$, in the ground model, so that $f(x)\mathrel{F} y$. This will imply that $\P\force \tau \mathrel{E} \check{x}$, concluding that $(\P,\tau)$ is pinned. Note that the statement `$(\exists x\in X) f(x)\mathrel{F} y$' is true after forcing with $\P$, as witnessed by $\tau$. As this is an analytic statement, we conclude from Mostowski's absoluteness theorem there is such $x$ in the ground model.
\end{proof}
\begin{cor}\label{cor: pinned preserved by reductions}
If $F$ is pinned and $E\leq_B F$ then $E$ is pinned.
\end{cor}
Another motivation to study Borel reducibility is to compare the complexity of Polish groups and their actions. Recall that $S_\infty$ is an example of a group which is not CLI.
It follows from Corollary~\ref{cor: pinned preserved by reductions}, together with Theorem~\ref{thm: cli actions pinned}, that the orbit equivalence relation induced by the $S_\infty$ action described in Example~\ref{example: unpinned Sinfty action} is not Borel reducible to any orbit equivalence relation induced by a CLI group.\footnote{This proof was first given by Hjorth~\cite{Hjorth-orbit-cardinals-1999}. See~\cite{Lupini-Panagiotopoulos2018-GamesOrbitsPlayBorelObstructions} for a different proof of this fact.} More generally:

\begin{prop}\label{prop: non CLI has action no red to CLI}
    If $G$ is a non-CLI Polish group then $G$ induces some orbit equivalence relation which is not Borel reducible to one induced by a CLI group.
\end{prop}
\begin{proof}
If $G$ is not CLI, then by Theorem~\ref{theorem: Hjorth-Thompson} it induces some orbit equivalence relation which is not pinned. Since CLI group actions are always pinned, the result follows from Corollary~\ref{cor: pinned preserved by reductions}.
\end{proof}
Proposition~\ref{prop: non CLI has action no red to CLI} is part of a general line of inquiry. For example, Solecki~\cite{Solecki2000-ActionsNonCompactNonLocallyCompactPolishGroups} proved that if $G$ is not compact then it induces an orbit equivalence relation which is not Borel reducible to one induced by a compact group. Whether the analogous result is true for locally compact groups is still open (see~\cite{Kechris-Malicki-Panagiotopoulos-Zielinski}).
The only known proof of Proposition~\ref{prop: non CLI has action no red to CLI} is the given one,  which relies on virtual classes.\footnote{For \emph{non-Archimedean groups}, a different proof of Proposition~\ref{prop: non CLI has action no red to CLI} is given in~\cite[Application~2]{Kechris-Malicki-Panagiotopoulos-Zielinski}. }

Another motivation to study Borel reducibility is to measure the complexity of classification problems in mathematics. Many such problems can be presented as an analytic equivalence relation on a Polish space. Recall that, for an equivalence relation $E$ on $X$, a \emph{complete classification} is a map $c\colon X \to I$ so that
\begin{equation*}
    x_1 \mathrel{E} x_2 \iff c(x_1) = c(x_2)\textrm{, for all }x_1,x_2\in X.
\end{equation*}
To be mathematically meaningful, we would like the map $c$ to be `reasonably definable'. Furthermore, we would want the set of \emph{classifying invariants} $I$ to be a simple as possible.
\begin{example}
    An equivalence relation $E$ on $X$ is called \emph{smooth} if there is a Borel map $c\colon X\to \R$ which is a complete classification of $E$. That is, there is a (Borel definable) complete classification using real numbers as invariants. Note that in this case $c$ is a Borel reduction of $E$ to $=_\R$.
\end{example}

The celebrated $E_0$-dichotomy, due to Harrington, Kechris, and Louveau, shows that for Borel equivalence relations there is a ``next cardinality'' after $=_\R$.
A classification problem $E$ is said to be {\bf concretely classifiable} if ${E}\leq_B {=_\R}$. That is, if there is a Borel measurable complete classification using real numbers as invariants.
\begin{theorem}[\cite{HKL90}]\label{thm: HKL dichotomy}
    Let $E$ be a Borel equivalence relation. If $E$ is not concretely classifiable, then ${E_0}\leq_B E$.
\end{theorem}

We now introduce the \emph{Friedman-Stanley jump hierarchy}, which is used to measure `classifiability' of various equivalence relations, using hereditarily countable invariants.

Given an equivalence relation $E$ on $X$, the \emph{Friedman-Stanley jump} of $E$ is the equivalence relation $E^+$ on $X^\N$ defined by
\begin{equation*}
    x\mathrel{E^+}y \iff \forall n \exists m (x(n)\mathrel{E} y(m)) \textrm{ and } \forall n \exists m (y(n) \mathrel{E} x(m)),
\end{equation*}
equivalently, if  $\set{[x(n)]_E}{n\in\N}=\set{[y(n)]_E}{n\in\N}$. The quotient $X^\N/E^+$ may be identified with $\mathcal{P}_{\aleph_0}(X/E)$, the countable powerset of $X/E$. 

Friedman and Stanley~\cite{FS89} proved that this is a \emph{jump operator} on Borel equivalence relations. That is, $E <_B E^+$ for any Borel equivalence relation $E$ with more than one equivalence class.

\begin{example}\label{example: =+ unpinned}
    Let $=^+$ be $(=_\R)^+$, defined on $\R^\N$ by $x =^+ y\iff \set{x(n)}{n\in\N} = \set{y(n)}{n\in\N}$. $=^+$ is Borel bireducible with orbit equivalence relation from Example~\ref{example: unpinned Sinfty action}, and the isomorphism relation from Example~\ref{example: iso unary predicates}. 
\end{example}
The iterated Friedman-Stanley jumps, $=^{+\alpha}$, are defined recursively, where $=^{+1}$ is $=^+$, $=^{+(\alpha+1)}$ is $(=^{+\alpha})^+$, and we take products at limit stages (see \cite[12.2.6]{Gao09}).

A classification problem is considered \emph{classifiable using countable sets of reals as complete invariants} if it is Borel reducible to $=^{+}$; ``classifiable using countable sets of countable sets of reals as complete invariants'' if it is Borel reducible to $=^{+2}$; and so on.

We will see below that for $\alpha<\beta$, ${=^{+\beta}}$ is not Borel reducible to $=^{+\alpha}$ (Example~\ref{example: FS hierarchy strict}), as they have different pinned cardinals. Here we record the follow generalization of Corllary~\ref{cor: pinned preserved by reductions}, which follows in the same manner from Lemma~\ref{lemma: homomorphism respects virtual classes}.
\begin{cor}[{\cite[2.5.4]{Larson-Zapletal-Geometric-Set-Theory}}]\label{cor: pinned cardinal under reductions}
If $E\leq_B F$ then $\kappa(E) \leq \kappa(F)$.
\end{cor}

\begin{remark}\label{remark: non-borel abs reductions}
    For Lemma~\ref{lemma: homomorphism respects virtual classes}, and the corollaries, the assumption that the reduction is Borel was only used to conclude that this map is well defined, and is still a reduction, in any generic extension. We will consider also reductions with this absoluteness property which may not be Borel.
\end{remark}

\section{Potential invariants}\label{section: potential invariants}
Our study of classifiability here will rely on the following notion of \emph{absolute classification}. This focuses on abstract set theoretic absoluteness properties, thus initially divorcing the study of classifications from the Polish / Borel / analytic structure. Nevertheless, it will be applied to prove results in the Borel context.

\begin{defn}\label{defn: absolute classification}
Let $E$ be an equivalence relation on $X$. Say that $c\colon X \to I$ is an \emph{absolute complete classification} if
\begin{enumerate}
    \item The map $c\colon X\to I$ is defined in some set theoretic way ($c(x)=A\iff \psi(x,A)$, for some set theoretic formula $\psi$.).
    \item In any ZF extension $V\subset N$, $\psi$ still defines a map which is a complete classification of $E$.
    \item Given ZF models $V\subset N\subset W$, if $x$ and $A$ are in $N$ and $N\models \psi(x,A)$, then $W\models \psi(x,A)$.
\end{enumerate}
Similarly, a map $c\colon X\to I$ is an \emph{absolute $E$-invariant map} if the it satisfies the above with `complete classification' replaced by `$E$-invariant', that is, $x_1\mathrel{E}x_2 \implies c(x_1) = c(x_2)$.
\end{defn}
The third condition says that the calculation of the invariant of $x$, $A=c(x)$, does not change as we move to a generic extension. This is the crucial aspect making such classifications ``reasonable''. For example, it prevents the classification $x\mapsto [x]_E$ from being ``reasonable'' when $E$ is not a countable equivalence relation.
In a sense, it is a generous way of saying that the invariant $c(x)$ can be \textit{computed from $x$}. That is, the computation is local, and does not depend on things unrelated to $x$, like some set theoretic truths in the universe.

\begin{example}
    For an isomorphism relation $\cong_{\mathcal{L}}$, the map
\begin{equation*}
    M\mapsto \varphi_M,
\end{equation*}
sending a model to its Scott sentence, is an absolute complete classification as above. Furthermore, in this case the invariants $\varphi_M$ can be coded by hereditarily countable sets.
\end{example}

In more concrete scenarios, there is often a nice absolute complete classification, using hereditarily countable sets as invariants, of a more simple combinatorial nature. The seemingly technical conditions (2) and (3) above are always trivial to verify.

\begin{example}[Absolute classification for Friedman-Stanley jumps]\label{example: abs class for FS jumps}
    The map $\R^\N \to \mathcal{P}_{\aleph_0}(\R)$, $x\mapsto \set{x(n)}{n\in\N}$, is an absolute complete classification of $=^+$.
    
    Consider the second Friedman-Stanley jump $=^{++}$ defined on the space $(\R^{\N})^\N$. The map $(\R^\N)^\N \to \mathcal{P}_{\aleph_0}\mathcal{P}_{\aleph_0}(\R)$,
\begin{equation*}
     x\mapsto \set{\set{x(n)(m)}{m\in\omega}}{n\in\omega}
\end{equation*}
is an absolute complete classification of $=^{++}$. 

Similarly, there is an absolute complete classification of $=^{+\alpha}$ using invariants in $\mathcal{P}^\alpha_{\aleph_0}(\R)$. See also~\cite[7.4]{Shani2024-ClassifyingInvariantsE1TailGenericReal}.
\end{example}
\begin{example}[Absolute classification for CBERs]\label{example: abs class for CBERs}
    Suppose $E$ is a countable Borel equivalence relation (CBER), that is, every $E$-class is countable. By the Feldman-Moore theorem~\cite[Theorem~7.1.4]{Gao09}, such $E$ is the orbit equivalence relation induced by some Borel action of a countable group (recall Example~\ref{example: countable group action is pinned}). In this case, the map $x\mapsto [x]_E$ \emph{is} an absolute complete classification. The point is that the $E$-class $[x]_E$ does not change in generic extensions, and therefore condition (3) holds. 
\end{example}

\begin{remark}
Let $E$ and $F$ be analytic equivalence relation on Polish spaces $X$ and $Y$ respectively.
Suppose $F$ admits an absolute complete classification $y\mapsto B_y$ as above.
Assume further that $E$ is Borel reducible to $F$. Then $E$ admits an absolute complete classification as well (with the same type of invariants).
\end{remark}

\subsection{Unclassifiability of $E_0$}

The fact that ${E_0}\not\leq_B {=_\R}$, that is, is not classifiable using real numbers, is true in greater generality. For example, in $L(\R)$ there is no injective map from $2^\N / E_0$ into $\mathcal{P}(\alpha)$ for any ordinal $\alpha$. (See~\cite{Hjorth-1995-dichotomy-definable-universe}, \cite{Caicedo-Ketchersid-2010}. Also~\cite[7.7]{Shani2024-ClassifyingInvariantsE1TailGenericReal}.) In terms of absolute classifications this is expressed as follows.

\begin{prop}\label{prop: no classification E0 P(On)}
    There is no absolute complete classification of $E_0$ using invariants which are sets of ordinals. 
\end{prop}
\begin{proof}[Proof sketch]

    Assume that $x\mapsto B_x$ is an absolute $E_0$-invariant map where $B_x$ is always a set of ordinals. 
    Let $x\in 2^\N$ be a Cohen generic real over $V$. 
    The key point here is the weak homogeneity of Cohen forcing $\P$: given any two conditions $p,q\in\P$ there is an automorphism $\gamma$ of $\P$ so that $\gamma\cdot p$ is compatible with $q$. Moreover, these automorphisms change the generic real at only finitely many coordinates, so they preserve the $E_0$-class of the generic real. It follows that for any ordinal $\alpha$ and any $p\in\P$, if $p\force \check{\alpha} \in B_{\dot{x}}$ then $\check{\alpha} \in B_{\dot{x}}$ is forced by $\mathbb{P}$ (see the argument in~\cite[10.19]{Kanamori2003-higher-infinite}).

    Define a set $B$ in the ground model containing all ordinals $\alpha$ so that $\check{\alpha} \in B_{\dot{x}}$ is forced by $\P$. We conclude that $\check{B} = B_{\dot{x}}$ is forced. Finally, given two mutually generic reals $x,y$ over $V$, $x\not\mathrel{E_0}y$ yet $B_x = B = B_y$, and therefore $x\mapsto B_x$ is not a complete classification in $V[x,y]$.
\end{proof}
\begin{remark}
    This line of thought is expanded on in~\cite{Shani2026Ergodicity} to produce anti-classification results using higher-rank invariants.
\end{remark}

\subsection{Potential invariants}

\begin{defn}[Potential invariants]
Let $E$ be an equivalence relation on a Polish space $X$ and $x\mapsto A_x$ an absolute complete classification of $E$.
Say that a set $A$ is a \emph{potential E-invariant} if in some forcing extension there is an $x$ in $X$ such that $A = A_x$.
If $A$ is a potential invariant for $E$, say that $A$ is \emph{trivial} if there is an $x$  in the ground model such that $A=A_x$. In a given model in which there is some $x$ so that $A = A_x$, we will say that $A$ is \emph{realized}.
\end{defn}

\begin{example}
    In Example~\ref{example: abs class for FS jumps}, the potential invariants for $=^+$ (with this fixed absolute classification) are precisely all sets of reals. The potential invariants for $=^{+\alpha}$ are all sets in $\mathcal{P}^\alpha(\R)$.
\end{example}

Potential invariants directly correspond to stable virtual classes, as explained below. This approach to study virtual classes is essentially equivalent to the one taken by Ulrich, Rast, and Laskowski~\cite{Ulrich-Rast-Laskowski-2017}. See~\cite[Section~4]{Panagiotopoulos-Shani-Bshifts}.

\begin{lemma}\label{lemma: virtual classes and potential invariants correspondence}
For $E$ as above, there is a one-to-one correspondence between
\begin{itemize}
    \item stable virtual $E$-classes $(\P,\tau)$, and
    \item potential invariants $A$,
\end{itemize}
such that $(\P,\tau)$ is pinned if and only if $A$ is trivial. More specifically, a potential invariant $A$ corresponds to $(\P,\tau)$ if and only if $\mathbb{P}\Vdash A_{\tau}=\check{A}$.
\end{lemma}
\begin{proof}
Let $(\P,\tau)$ be a stable virtual $E$-class. Let $G_l\times G_r$ be $\mathbb{P}\times \mathbb{P}$-generic and let $x_l,x_r$ be the interpretations of $\tau$ according to $G_l$,$G_r$ respectively.
Since $x_l$ and $x_r$ are $E$-related, it follows that $A=A_{x_l}=A_{x_r}$.
Furthermore, this set $A$ is in the intersection $V[G_l]\cap V[G_r]$, which is equal to $V$ by mutual genericity.
If $(\P,\tau)$ is pinned there is $x\in V$ such that $x\mathrel{E}x_l$. In particular, $A_x=A_{x_l}=A$, so $A$ is a trivial.
Conversely, if there is $x\in V$ with $A=A_x$ then $x$ witnesses that $(\P,\tau)$ is pinned: given any $\mathbb{P}$-generic $G$ over $V$, $A_{\tau[G]}=A=A_x$, so $\tau[G]$ is $E$-related to $x$.

Now let $A$ be a potential invariant for $E$. By assumption there is a poset $\mathbb{Q}$, a generic $G$ and $x\in V[G]$ such that $A=A_x$.
Let $\tau$ be a $\mathbb{Q}$-name such that $\tau[G]=x$. 
Fix a condition $q\in\mathbb{Q}$ such that $q$ forces that $A_{\tau}=A$ and define $\mathbb{P}=\mathbb{Q}\restriction p$.
Now $(\P,\tau)$ is a stable virtual $E$-class such that $\mathbb{P}\Vdash A_\tau=A$.

\end{proof}
A corollary of the proof is that the map $(\P,\tau)\mapsto A$ described there is a complete classification of all stable virtual $E$-classes, up to $E$-equivalence, where the classifying invariants are precisely the potential invariants for $E$.
\begin{cor}\label{cor: pot invs pin card}
For $E$ as above, the pinned cardinal $\kappa(E)$ is the smallest cardinal $\kappa$ such that any potential $E$-invariant is trivial in a generic extension by a poset of size $<\kappa$.
\end{cor}
\begin{example}\label{example: FS hierarchy strict}
    For $1\leq\alpha<\omega_1$, $\kappa(=^{+\alpha}) = \beth_\alpha^+$. In particular, for $\alpha<\beta$, ${=^{+\beta}}\not\mathrel{\leq_B} {=^{+\alpha}}$.
\end{example}
See \cite[2.5.5]{Larson-Zapletal-Geometric-Set-Theory} for a proof of the full Friedman-Stanley theorem using these ideas. The original proof of Friedman and Stanley used Borel determinacy.

\section{Cardinal arithmetic considerations}\label{section: cardinal arithmetic}

In this section we consider some applications of Corollary~\ref{cor: pinned cardinal under reductions} where the desired inequality between the pinned cardinals is not proved outright, but is consistent. This will suffices to conclude Borel irreducibility, as the latter is absolute.
\begin{remark}
    For Borel equivalence relations $E$ and $F$, the statement `${E}\leq_B{F}$' is absolute for forcing extensions.
\end{remark}
This follows from Shoenfield absoluteness, as `${E}\leq_B{F}$' can be written as a $\mathbf{\Sigma}^1_2$ statement.

\subsection{Below $=^+$}

The first example of an unpinned Borel equivalence relation was $=^+$, specifically, appearing in Hjorth's proof that $=^+$ is not Borel reducible to a CLI group action (see Example~\ref{example: =+ unpinned}). Kechris asked if $=^+$ is the minimal example. 
\begin{question}[see~{\cite[Question 17.6.1]{Kano08}}]\label{question: kechris question on unpinned BERS}
If $E$ is an unpinned Borel equivalence relation, must $=^+$ be Borel reducible to $E$?     
\end{question}
This was refuted by Zapletal in \cite{Zap11}. We present a counterexample. 
Consider the graph $\mathcal{G}$ defined on $2^\N$ by\footnote{Zapletal used a different graph, see \cite[Fact~2.2]{Zap11}. This version was suggested by Clinton Conley.}
\begin{equation*}
    x\mathrel{\mathcal{G}}y\iff x\leq_T y \textrm{ or } y\leq_T x,
\end{equation*}
where $\leq_T$ is the Turing reducibility relation on $2^\N$. One can verify that:
\begin{enumerate}
    \item $\mathcal{G}$ has a clique of size $\aleph_1$;
    \item $\mathcal{G}$ does not have cliques of size $\aleph_2$.
\end{enumerate}
Let $\mathcal{C}\subset(2^\N)^\N$ be the set of all $x\in (2^\N)^\N$ such that $\set{x(n)}{n\in\N}$ is a $\mathcal{G}$-clique.
Consider the Borel equivalence relation $E$ defined as $(=_{2^\N})^+\restriction\mathcal{C}$, the restriction of $(=_{2^\N})^+$ to the (invariant) Borel set $\mathcal{C}$.

\begin{example}[Zapletal's counterexample]\label{example: Zapletal counterexample}
    The equivalence relation $E$ is unpinned, yet it does not Borel reduce $=^+$.
\end{example}

Note that the map $x\mapsto\set{x(n)}{n\in\omega}$ remains an absolute complete classification of $E$.
The potential invariants are precisely all sets of reals $A\subset 2^\N$ which form a $\mathcal{G}$-clique. In particular, all the potential invariants are of size $\leq\aleph_1$, and so $\kappa(E) \leq \aleph_1^+$.
Also, any uncountable $\mathcal{G}$-clique $A\subset 2^\N$ is a non-trivial potential invariant. It follows that $E$ is not pinned, and $\kappa(E) = \aleph_1^+$.

\begin{claim}
$=^+$ is not Borel reducible to $E$.    
\end{claim}
\begin{proof}
    This follows from Corollary~\ref{cor: pinned cardinal under reductions}. More specifically, move to a forcing extension in which CH fails: $\beth_1 > \aleph_1$. In this extension, $\kappa(E) = \aleph_1^+ < \beth_1^+ = \kappa(=^+)$, and therefore $=^+\not\leq_B E$. Finally, the statement `$=^+\leq_B E$' is absolute for forcing extensions, and therefore $=^+$ is not Borel reducible to $E$ in the ground model as well.
\end{proof}

\subsection{A comic relief}
For $x\in 2^\N$, let $x'$ be its Turing jump. 
Recall the following fact from computability theory.
\begin{theorem}\label{thm: descending jump sequence}
    There exists a sequence of reals $x_0, x_1, \dots$ so that $x_n \geq_T x'_{n+1}$.
\end{theorem}
Define $x\prec y \iff x' \leq_T y$. Define a graph $\mathcal{G}$ on $2^\N$ by
\begin{equation*}
    x\mathrel{\mathcal{G}}y\iff x\prec y \textrm{ or } y\prec x.
\end{equation*}
Define $\mathcal{C}\subset (2^\N)^\N$ as all sequences enumerating a $\mathcal{G}$-cliques. Note that $\mathcal{C}$ is a Borel set. Let $E$ be $(=_{2^\N})^+\restriction\mathcal{C}$.

Let $\seqq{x_\alpha}{\alpha<\omega_1}$ be a $\leq_T$-increasing sequence so that $x_{\alpha+1} = (x_\alpha)'$. Then $\set{x_\alpha}{\alpha<\omega_1}$ is a non-trivial potential invariant for $E$, and so $E$ is not pinned. In particular, ${E}\not\leq_B {=_\R}$ (recall Example~\ref{example: =_R is pinned}). Since $E$ is Borel, it follows from Theorem~\ref{thm: HKL dichotomy}  that $E_0 \leq_B E$.

\begin{proof}[Proof of Theorem~\ref{thm: descending jump sequence}]


Assume for contradiction that the theorem fails, then the relation $\prec$ is wellfounded. For $x\in \mathcal{C}$, let $A_x$ be an enumeration of $\set{x(n)}{n\in\N}$ of order type $\mathrm{o.t.}(\prec\restriction \set{x_n}{n\in\N})$. Then $x\mapsto A_x$ is an absolute complete classification of $E$, using $(2^\N)^{<\omega_1}$ as invariants. The latter may be coded as members of $2^{<\omega_1}$.
We conclude that $E_0$ admits an absolute complete classification using sets of ordinals as invariants, contradicting~Proposition~\ref{prop: no classification E0 P(On)}.\footnote{Another way of reaching the contradiction is to show that the classification $x\mapsto A_x$ is an `Ulm-type classification' (see~\cite{Hjorth-Kechris-Ulm-1995}), contradicting the fact that $E_0$ does not admit such classification.}
\end{proof}

\subsection{Analytic equivalence relations}

In the context of non-Borel analytic equivalence relation, especially non-orbit equivalence relations, the common notion of reducibility is {\it absolutely ${\Delta}^1_2$-reducibility}, see~\cite[Secition~9.1]{Hjo00}.\footnote{See also the discussion in~\cite[Section~9.2]{Gao09}. $\Delta^1_2$ reductions are sometimes considered as well, in which case results often rely on absoluteness assumptions beyond ZFC.} Corollary~\ref{cor: pinned cardinal under reductions} still holds: $\kappa(E)\leq\kappa(F)$ if there is a is an absolute $\Delta^1_2$-reduction from $E$ to $F$. In fact, this is true if there is a reduction which is an absolute map as in Definition~\ref{defn: absolute classification}, where `complete classification' is replaced with `reduction'. We will call such map an \emph{absolute reduction}. We prove below a negative absolute reducibility result, which in particular implies a negative absolutely $\Delta^1_2$-reducibility result.

For analytic equivalence relations, the pinned cardinal may be unbounded, in which case it is not very useful. Instead, the following local notion may provide meaningful information.

\begin{defn}[{\cite[2.5.1]{Larson-Zapletal-Geometric-Set-Theory}}]
Let $\P$ be a poset. Consider all stable virtual classes of the form $(\P,\tau)$, up to $E$-equivalence. Let $\lambda(E,\P)$ be the cardinality of this quotient.
\end{defn}
From Lemma~\ref{lemma: homomorphism respects virtual classes} we again see:
\begin{lemma}\label{lemma: absolute reduction implie lambda cardinal inequality}
    If there is an absolute reduction from $E$ to $F$, then $\lambda(E,\P)\leq \lambda(F,\P)$
\end{lemma}
Suppose now $E$ admits an absolute classification, $x\mapsto A_x$, as in Section~\ref{section: potential invariants}. Recall Lemma~\ref{lemma: virtual classes and potential invariants correspondence}, that there is a one-to-one correspondence taking a stable virtual $E$-class $(\P,\tau)$ to a potential invariant $A$ so that $\P\force A_\tau = \check{A}$.

\begin{cor}\label{cor: local lambda cardinal in terms of pot invs}
    $\lambda(E,\P)$ is the cardinality of the set of all potential invariants for $E$ which become trivial after forcing with $\P$.
\end{cor}
\begin{example}
    For $E_{\omega_1}$, the potential invariants are ordinals, the trivial ones are countable ordinals. The ordinals which become countable after forcing with $\mathrm{Col}(\omega,\kappa)$ are precisely the ordinals below $\kappa^+$, so $\lambda(E_{\omega_1},\mathrm{Col}(\omega,\kappa)) = \kappa^+$.
\end{example}
\begin{example}
    For $=^+$ the potential invariants are sets of reals, the trivial ones are the countable sets of reals. The sets of reals which become countable after forcing with $\mathrm{Col}(\omega,\omega_1)$ are precisely those of size $\leq \aleph_1$, so $\lambda(=^+,\mathrm{Col}(\omega,\omega_1)) = \beth_1^{\aleph_1}$.
\end{example}

We present here an application due to Calderoni and Thomas~\cite{Calderoni-Thomas-2019}. Consider the isomorphism relation $\cong_{\mathrm{TA}}$, and the bi-embeddability relation $\equiv_{\mathrm{TA}}$, for countable reduced torsion abelian groups. Both equivalence relations have unbounded pinned cardinals. Calderoni and Thomas~\cite{Calderoni-Thomas-2019} proved that $\equiv_{\mathrm{TA}}$ is strictly below $\cong_{\mathrm{TA}}$ with respect to absolutely ${\Delta}^1_2$-reducibility.\footnote{In~\cite{Calderoni-Thomas-2019} they consider $\Delta^1_2$-reductions, under the assumption that there exists a Ramsey cardinal, which ensures that such maps are absolute in their setting.
} 

Countable torsion abelian $p$-groups are classified by their Ulm-invariants. We focus here on reduced torsion abelian $p$-groups for a fixed $p$. A group is \emph{reduced} if it has no non-trivial divisible subgroups. We briefly recall Ulm's classification result.
Given an abelian $p$-group $C$, define the transfinite sequence of its \emph{Ulm subgroups} as follows. $C^0 = C$. Given $C^\alpha$, for an ordinal $\alpha$, $C^{\alpha+1} = \bigcap_{n\in\N} p^n C^\alpha$. For a limit ordinal $\delta$, $C^\delta = \bigcap_{\alpha<\delta} C^\alpha$. This process eventually stabilizes at some stage $\kappa(C)$. The final subgroup $C^{\kappa(C)}$ is divisible, and is therefore trivial under our assumption. Let $\sigma(\lambda,k)\in \omega\cup\{\omega\}$ be the number of groups of order $p^{k+1}$ appearing in a decomposition of the \emph{Ulm factor} $C^\lambda/C^{\lambda+1}$ as a direct sum of cyclic groups.

\begin{fact}[Ulm classification. {See~\cite[7]{Zippin1935-CountableTorsionGroups},~\cite[Theorem~1.6]{Fuchs2015-AbelianGroups}}]
The map 
\begin{equation*}
    C \mapsto \sigma(C) = \seqq{\sigma(\lambda,k)}{\lambda < \kappa(C),\, k\in\N},
\end{equation*}
is a complete classification of countable reduced abelian $p$-groups. 
\end{fact}
\begin{obs}
    The map $C\mapsto \sigma(C)$ is absolute for generic extensions. That is, for a countable reduced abelian $p$-group $C$, $\sigma(C)$ remains the same when calculated in a forcing extension.
\end{obs}
Given a sequence $A = \seqq{\sigma(\lambda,k)}{\lambda<\kappa,\, k\in\N}$, where $\kappa$ is an ordinal and $\sigma(\lambda,k)\leq\omega$, we may ask if $A$ is a classifying invariant for the classification above, that is, if there is a reduced abelian $p$-group $C$ so that $\sigma(C) = A$. The countable case was answered by Zippin.
\begin{thm}[Zippin~\cite{Zippin1935-CountableTorsionGroups}]\label{theorem: Zippin's theorem} Assume that 
\begin{itemize}
    \item $\kappa$ is countable;
    \item for any $\lambda<\kappa$ there is some $k$ so that $\sigma(\lambda,k)\neq 0$;
    \item for $\lambda+1<\kappa$ there are infinitely many $k$ so that $\sigma(\lambda,k)\neq 0$.
\end{itemize}
Then there is a countable reduced abelian $p$-group $C$ so that $\sigma(C) = \seqq{\sigma(\lambda,k)}{\lambda<\kappa,\, k\in\N}$.
\end{thm}

We sketch the proof that there is no absolute reduction from $\cong_{\mathrm{TA}}$ to $\equiv_{\mathrm{TA}}$. For a fixed prime $p$, let $\cong_p$ be the isomorphism relation restricted to reduced torsion abelian $p$-groups. Following \cite{Calderoni-Thomas-2019}, we show that there is no absolute reduction from $\cong_p$ to $\equiv_{\mathrm{TA}}$. By Lemma~\ref{lemma: absolute reduction implie lambda cardinal inequality} it suffices to show that $\lambda(\cong_p,\P) > \lambda(\equiv_{\mathrm{TA}},\P)$, for some poset $\P$, in some forcing extension. We show below (Propositions 5.8 and 5.9 in~\cite{Calderoni-Thomas-2019}) that
\begin{enumerate}
        \item $\lambda(\cong_p,\mathrm{Col}(\omega,\omega_1)) \geq 2^{\aleph_1}$;
        \item $\lambda(\equiv_{\mathrm{TA}},\mathrm{Col}(\omega,\omega_1)) \leq \aleph_2^{\aleph_0}$.
    \end{enumerate}
\begin{cor}[{\cite{Calderoni-Thomas-2019}}]
    There is no absolute reduction of $\cong_p$ to $\equiv_{\mathrm{TA}}$.
\end{cor}
\begin{proof}
Working in a generic extension in which $2^{\aleph_0} = \aleph_1$ and $2^{\aleph_1} > \aleph_2$ we have
\begin{equation*}
    \lambda(\cong_p,\mathrm{Col}(\omega,\omega_1)) \geq 2^{\aleph_1} > \aleph_2 = \aleph_2^{\aleph_0}  \geq \lambda(\equiv_{\mathrm{TA}},\mathrm{Col}(\omega,\omega_1)),
\end{equation*}
concluding the desired irreducibility.
\end{proof}

\subsubsection*{Proof of (1)}
\begin{remark}
    Suppose $\sigma = \seqq{\sigma(\lambda,k)}{\lambda<\kappa,\, k\in\N}$ is a sequence satisfying the last two bullet points in Theorem~\ref{theorem: Zippin's theorem} (that is, $\kappa$ is not assumed to be countable). In any forcing extension in which $\kappa$ is countable, $\sigma$ satisfies all conditions of Theorem~\ref{theorem: Zippin's theorem}, and therefore $\sigma$ is a classifying invariant in that extension. That is, $\sigma$ is a potential classifying invariant for $\cong_p$.
\end{remark}

For $\xi\in 2^{\omega_1}$, define $\sigma^\xi = \seqq{\sigma^\xi(\lambda,k)}{\lambda<\omega_1,\, k\in\N}$, $\sigma^\xi(\lambda,k)\in\{0,1\}$, by
\begin{equation*}
\textrm{if }\xi(\lambda)=0\textrm{, then }    \sigma^\xi(\lambda,k) = 1 \iff k\textrm{ is even}
\end{equation*}
\begin{equation*}
\textrm{if }\xi(\lambda)=1\textrm{, then }    \sigma^\xi(\lambda,k) = 1 \iff k\textrm{ is odd}
\end{equation*}

Then $\set{\sigma^\xi}{\xi\in 2^{\omega_1}}$ are distinct potential invariants for $\cong_p$ which become trivial after collapsing $\omega_1$. By Corollary~\ref{cor: local lambda cardinal in terms of pot invs} we conclude that $\lambda(\cong_p,\mathrm{Col}(\omega,\omega_1)) \geq 2^{\aleph_1}$.

\subsubsection*{Proof sketch of (2)}
Let $\mathcal{A}_p$ be the domain of $\equiv_p$.
Calderoni and Thomas show that there is an absolute complete classification of $\equiv_p$, $c_p\colon \mathcal{A}_p\to I_p$, with classifying invariants $I_p \subset \omega_1\times\omega\times\omega$. 

This in turn gives an absolute complete classification of $\equiv_{\mathrm{TA}}$ with classifying invariants $\prod_{p}I_p$, sending an abelian torsion group $C$ to the sequence $\seqq{c_p(C_p)}{p}$ where $C_p$ is the $p$-primary component of $C$ (see the proof of~\cite[Proposition~5.9]{Calderoni-Thomas-2019}). 

In this case, the potential invariants for $\equiv_{\mathrm{TA}}$ are members of $\prod_p(\mathrm{Ord}\times\omega\times\omega)$, and those which are realized after forcing with $\mathrm{Col}(\omega,\omega_1)$ are members of $\prod_{p}(\omega_2\times\omega\times\omega)$. By Corollary~\ref{cor: local lambda cardinal in terms of pot invs}, $\lambda(\equiv_{\mathrm{TA}},\mathrm{Col}(\omega,\omega_1))$ is bounded by the cardinality of $\prod_p(\omega_2\times\omega\times\omega)$, which is $ \aleph_2^{\aleph_0}$.

Finally, we briefly describe the absolute classification $c_p$. Fix an enumeration $\seqq{R_{p,m}}{m\in\omega}$ of representatives of the countably many bi-embeddability classes of countable $\Sigma$-cyclic $p$-groups. The map $c_p$ sends a countable abelian $p$-group $C$ to a triple $(\alpha,m,d)$ so that
\begin{itemize}
    \item if the rank of $C^{\kappa(C)}$ is infinite then $\alpha = m = d = 0$;
    \item if the rank of $C^{\kappa(C)}$ is finite and $\kappa(C)$ is a limit ordinal, then $\alpha = \kappa(C)$, $d = \mathrm{rk}(C^{\kappa(C)})$ and $m = 0$;
    \item if the rank of $C^{\kappa(C)}$ is finite and $\kappa(C)$ is a successor ordinal $\beta + 1$, then $\alpha = \kappa(C)$, $d = \mathrm{rk}(C^{\kappa(C)})$ and $m$ is chosen so that the Ulm factor $C^{\beta}/C^{\beta+1}$ is bi-embeddable with $R_{p,m}$.
\end{itemize}
The absoluteness of the map is evident. The fact that this is a complete classification of $\equiv_p$ follows from~\cite[Theorem~4.11]{Calderoni-Thomas-2019} (see the proof of~\cite[Proposition~5.11]{Calderoni-Thomas-2019}).

\section{Choiceless models}
We saw that studying virtual equivalence classes in different models of set theory is useful to prove irreducibility results. For example, we were able to distinguish between various unpinned equivalence relations, by working in ZFC models with certain cardinal arithmetic assumptions, distinguishing their pinned cardinals. The analysis of virtual equivalence classes in the Solovay model also has far reaching applicaitons, see~\cite{Larson-Zapletal-Geometric-Set-Theory}. We mention one result in Section~\ref{subsec:unpinned in solovay}.

It turns out that much more information can be derived by studying virtual equivalence classes in arbitrary ZF models. This leads to finer Borel reducibility results, and in particular allows to distinguish between some equivalence relations which are pinned. This direction was first explored in~\cite{Shani-reducibility-symmetric-models-21}.

Recall the examples from Section~\ref{subsec: pinned ERs}. The proof that $=_\R$ is pinned (Example~\ref{example: =_R is pinned}), and the proof that a countable equivalence relation is pinned (Example~\ref{example: countable group action is pinned}) can be carried out in ZF. However, the proof in Example~\ref{example: product of countables is pinned} used the axiom of choice. Similarly Theorem~\ref{thm: cli actions pinned} used the axiom of choice, specifically DC. Below we use symmetric models in which DC, and various weak fragments of choice, fail.
In Section~\ref{subsec: E3 unpinned} we prove a Borel irreducibility result by considering the axiomatic strength (as a fragment of choice) of the statement `$E$ is pinned'. In Section~\ref{subsec: def pot inv} we consider finer questions of definability in symmetric models. 

Here we only briefly survey these ideas and apply them to give a proof that ${E_0^\N}$ is not Borel reducible to a countable Borel equivalence relation. There are various irreducibility results for which the only known proofs rely on the use of virtual equivalence classes in choiceless models. Some references are given below.



\subsection{Abstract nonsense}

Suppose $A$ is a set in some generic extension of $V$. Let $V(A)$ be the minimal transitive model of ZF extending $V$ and containing the set $A$. For example, this model can be written as the class directed union of $L(A,x)$ for $x\in V$.
We will sometimes call this the model \textbf{generated by $A$} (over $V$).

There are similar ways of ``generating models'' from a set $A$: $L(A)$, $\hod_{\mathrm{tc}\{A\}}$, $\hod_{V,\mathrm{tc}\{A\}}$, as well as various symmetric models.\footnote{See \cite[Chapter~13]{Jec03} for ordinal definability and \cite[Chapter~15]{Jec03}, \cite[Chapter~17]{Halbeisen2017-CombinatorialSetTheory} for symmetric models.}  
For the $A$'s we study here, all these models will have the same relevant properties. Also, in our examples the models $V(A)$ and $\hod_{V,\mathrm{tc}\{A\}}$ will coincide.

The minimality of $V(A)$ implies the following `definable closure' property.
\begin{fact}
\label{fact;definability-V(A)}
The following holds in $V(A)$.
For any set $X$, there is some formula $\psi$, parameters $\bar{a}$ from the transitive closure of $A$ and $v\in V$ such that $X$ is the unique set satisfying $\psi(X,A,\bar{a},v)$.
Equivalently, there is a formula $\varphi$ such that $X=\set{x}{\varphi(x,A,\bar{a},v)}$.
\end{fact}
\begin{proof}
    Work in the model $V(A)$. Consider the model $\mathrm{HOD}_{V,\mathrm{tc}\{A\}}$ of all hereditarily definable sets using parameters which are members of $V$, the transitive closure of $A$, as well as the set $A$ itself. (That is, all sets definable as in the statement of the fact.) Then $\mathrm{HOD}_{V,\mathrm{tc}\{A\}}$ is a transitive model of ZF (see~\cite[Theorem~13.26]{Jec03}), which extends $V$ and contains $A$. By minimality of $V(A)$, we conclude that it is equal to $\mathrm{HOD}_{V,\mathrm{tc}\{A\}}$, and so every set is definable in this way.
\end{proof}
We will be particularly interested in sets definable from $A$ and parameters in $V$ alone.
We will primarily work with models $V(A)$ in which the axiom of choice fails. 
\begin{fact}\label{fact: V(subset of V) AC}
    If $V$ satisfies AC and $A\subset V$ then $V(A)$ satisfies AC.
\end{fact}
In particular, if $A$ is a set of ordinals then $V(A)$ satisfies choice. If $x$ is member of a Polish space, then $x$ can be coded as a subset of $\N$, and therefore $V(x)$ satisfies choice as well.

\subsection{$E_0^\N$ as an unpinned equivalence relation}\label{subsec: E3 unpinned}
First let us see how pinned equivalence relations become unpinned.
Let $E_0^\N$ on $(2^\N)^\N$ be defined by pointwise-equivalence. Note that the map
\begin{equation*}
    x\mapsto A_x=\seqq{[x(n)]_{E_0}}{n\in\N}
\end{equation*}
is an absolute complete classification for $E_0^\N$ (recall Example~\ref{example: abs class for CBERs}). The invariants are countable sequences of $E_0$-classes.

Let $\P$ be the poset of all finite approximations to a member of $(2^\N)^\N$, ordered by extensions. That is, a condition in $\P$ is a finite sequence of finite binary sequences.
Fix $x\in(2^\N)^\N$ a $\P$-generic over $V$. Let $A_n=[x(n)]_{E_0}$ and $A=\seqq{A_n}{n\in\N}$. We also fix $\P$-names $\dot{A}_n$, $\dot{A}$ for these objects.
\begin{prop}\label{prop: no choice function E3}
In $V(A)$, $\prod_{n\in\N}A_n=\emptyset$.
\end{prop}
\begin{claim}\label{claim: E3 unpinned A is pot inv}
  In $V(A)$,   $A$ is a potential invariant for $E_0^\N$.
\end{claim}
It follows that in $V(A)$, $A$ is a non-trivial potential invariant for $E_0^\N$.
\begin{cor}
$E_0^\N$ is not pinned in $V(A)$.
\end{cor}
Recall that if $E$ is a countable Borel equivalence relation then ``$E$ is pinned'' is provable in ZF (Example~\ref{example: countable group action is pinned}). 
\begin{cor}
$E_0^\N$ is not Borel reducible to any countable Borel equivalence relation.
\end{cor}
\begin{proof}
In $V(A)$, we see that $E_0^\N$ is not Borel reducible to any countable Borel equivalence relation, by Corollary~\ref{cor: pinned preserved by reductions}. By absoluteness the same is true in $V$.
\end{proof}

\begin{proof}[Proof of Claim~\ref{claim: E3 unpinned A is pot inv}]
    In any extension of $V(A)$ where $\prod_{n\in\N}A_n$ is not empty, $A$ is a classifying invariant. This is the case, for example, if we collapse $\bigcup_{n\in\N}A_n$ to be countable. More explicitly, we may add a generic choice function $x\in\prod_{n\in\N}A_n$ by finite approximations.
\end{proof}
We now work towards the proof of Proposition~\ref{prop: no choice function E3}.
Let $\P_n$ be the poset of all finite approximations to a member of $(2^\N)^{n}$. We will use the following fact.
\begin{claim}
    For each $n$,
\begin{itemize}
    \item the tuple $(x_0,\dots,x_{n-1}) \in (2^\N)^{n}$ is $\P_{n}$-generic over $V$;
    \item $x_{n}\in (2^\N)^1$ is $\P_1$-generic over $V[x_0,\dots,x_{n-1}]$.
\end{itemize}
\end{claim}
This can be seen from the fact that the restriction map from $\P$ to $\P_n$ is a forcing projection (see~\cite[5.2]{Cummings2010-handbook}).

\begin{lemma}\label{lemma: symmetric E3 model supports}
Suppose $Z\in V(A)$, $Z\subset V$, and $Z$ is definable using $x_0,...,x_n$, $A$, and a parameter in $V$. Then $Z\in V[x_0,...,x_n]$.
\end{lemma}
\begin{proof}
Fix a formula $\varphi$ and a parameter $v\in V$ such that, in $V(A)$, 
\begin{equation*}
    z\in Z\iff \varphi(z,A,x_0,...,x_n,v).
\end{equation*}
\begin{claim}
Suppose $p,q\in \P$ are conditions so that their restrictions to $\P_{n+1}$ are compatible. Then $p,q$ cannot force conflicting statements about $\varphi^{V(\dot{A})}(\check{z},\dot{A},\dot{x}_0,...,\dot{x}_n,\check{v})$.
\end{claim}
\begin{proof}
Assume to the contrary, that $p\force\varphi^{V(\dot{A})}(\check{z},...)$ and $q\force\neg\varphi^{V(\dot{A})}(\check{z},...)$. Without loss of generality, assume that our generic $x\in(2^\N)^\N$ extends $p$.
Let $x'\in (2^\N)^\N$ be the result of making finite changes to $x_{n+1},x_{n+2},...$ so that $x'$ extends $q$. Note that $x'$ is $\P$-generic over $V$. Furthermore, $\dot{A}[x]=\dot{A}[x']=A$, and $x'_i=x_i$ for $i\leq n$.

Working in $V[x]$, we conclude that
\begin{equation*}
    \varphi^{V(A)}(z,A,x_0,...,x_n,v).
\end{equation*}
However, working in $V[x']$ we conclude that
\begin{equation*}
    \neg\varphi^{V(A)}(z,A,x_0,...,x_n,v),
\end{equation*}
a contradiction.
\end{proof}
Finally, we can define $Z$ in $V[x_0,...,x_n]$ as all $z\in V$ such that there is some $p\in\P$ which agrees with $x_0,...,x_n$ and such that $p\force\varphi^{V(\dot{A})}(\check{z},\dot{A},\dot{x}_0,...,\dot{x}_n,\check{v})$.
\end{proof}
\begin{proof}[Proof of Proposition~\ref{prop: no choice function E3}]
If $y\in \prod_{n\in\N}A_n$, then $y\in (2^\N)^\N$ may be viewed as a subset of $\N\times\N$, and therefore as a subset of $V$. If additionally $y\in V(A)$, we conclude from the lemma, and Fact~\ref{fact;definability-V(A)}, that $y\in V[x_0,\dots,x_n]$ for some $n\in\N$. Since $y_{n+1}\in A_{n+1}$, it only differs from $x_{n+1}$ on finitely many coordinates.
It follows that $x_{n+1} \in V[y_{n+1}]\subset V[y] \subset V[x_0,\dots, x_n]$. This is a contradition, as $x_{n+1}\in 2^\N$ is $\P_1$-generic over $V[x_0,\dots, x_n]$.  
\end{proof}

This direction is further explored in~\cite{Shani-countable-products}. For example, for countable Borel equivalence relations $E,F$ so that $E$ is $(\mu,F)$-ergodic, for some probability measure $\mu$, there is a symmetric model (a submodel of a random real extension) in which $E^\N$ is unpinned, yet $F^\N$ is pinned (see \cite[Proposition~3.11]{Shani-countable-products}). Also, there is a model in which $E^\N$ is pinned, for all countable Borel equivalence relations $E$, yet the axiom `countable choice for countable sets of reals' fails~\cite[Theorem~4.10]{Shani-countable-products}.

\subsection{Unpinned equivalence relations in the Solovay model}\label{subsec:unpinned in solovay}

Recall Question~\ref{question: kechris question on unpinned BERS}, whether an unpinned Borel equivalence relation must reduce $=^+$. For Zapletal's counterexample, Example~\ref{example: Zapletal counterexample}, we used the axiom of choice to prove that the equivalence relation is not pinned. Specifically, we used an $\aleph_1$-sequence of distinct members of $2^\N$. 
In contrast, Question~\ref{question: kechris question on unpinned BERS} has a positive answer in the Solovay model. This model was first introduced by Solovay to prove the consistency of ZF + DC + `all sets of reals are Lebesgue measurable' (see~\cite[Section~11]{Kanamori2003-higher-infinite}). More generally, only `definable' constructions are possible in the Solovay model, constructions which require the axiom of choice, beyond DC, tend to not work.

\begin{theorem}[{Larson-Zapletal~\cite[Corollary~2.8.13]{Larson-Zapletal-Geometric-Set-Theory}}]\label{thm: unpinned in solovay model for Borel ER}
In the Solovay model, the following are equivalent for a Borel equivalence relation $E$.
\begin{itemize}
    \item $E$ is not pinned;
    \item $=^+$ is Borel reducible to $E$.
\end{itemize}
\end{theorem}
In other words, $=^+$ is the minimal Borel equivalence relation, with respect to Borel reducibility, which has a \emph{definable} non-trivial stable virtual class. In particular, the equivalence relation from Example~\ref{example: Zapletal counterexample} \emph{is pinned} in the Solovay model.

\begin{remark}
We have seen two examples of the failure of absoluteness of `$E$ is pinned' between models of ZF: an equivalence relation which is unpinned, provably in ZFC, but pinned in the Solovay model; and $E_0^\N$, which is provably pinned in ZF + DC, but unpinned in some model of ZF. Larson and Zapletal proved that `$E$ is pinned' is absolute between models of ZFC~\cite[Theorem~2.7.1]{Larson-Zapletal-Geometric-Set-Theory}.
\end{remark}

We do not prove Theorem~\ref{thm: unpinned in solovay model for Borel ER} here. We note that it follows from a more general dichotomy for all analytic equivalence relations in the Solovay model (see~\cite[Theorem~2.8.11]{Larson-Zapletal-Geometric-Set-Theory}). 



\subsection{Definability of potential invariants}\label{subsec: def pot inv}

Let $E$ and $F$ analytic equivalence relations on Polish spaces $X$ and $Y$ respectively, and $f\colon X\to Y$ a Borel homomorphism from $E$ to $F$, 
that is, 
\begin{equation*}
    x\mathrel{E} y\implies f(x)\mathrel{F}f(y).
\end{equation*}
Then for a stable virtual $E$-class $(\P,\tau)$, $(\P,f(\tau))$ is a stable virtual $F$-class.
In other words, there is a map, definable using $f$ as a parameter, sending stable virtual $E$-classes to stable virtual $F$-classes, and this holds uniformly in any generic extension.

\begin{example}\label{example: map on potential invs}
Assume further that $E$ and $F$ admit absolute complete classifications $x\mapsto A_x$ and $y\mapsto B_y$ respectively.
Then stable virtual classes correspond to potential invariants (see Lemma~\ref{lemma: virtual classes and potential invariants correspondence}). In this case, a Borel homomorphism $f$ from $E$ to $F$ corresponds to a definable map, using as parameters $f,E,F$, and the complete classifications, sending potential $E$-invariants to potential $F$-invariants.

For concreteness, let us write it here. The map sends a potential $E$-invariant $A$ to the unique set $B$ satisfying
\begin{center}
    `for some (equivalently, any) $x\in X$ in a generic extension,\\ if $A=A_x$ then $B=B_{f(x)}$'.
\end{center}
That $B$ exists in the ground model follows from the mutual genericity lemma~\ref{lemma: mutual genericity}. Explicitly: let $(\P,\tau)$ be the stable virtual class so that $\P\force A_\tau = A$. Let $G, H$ be mutually $\P$-generics over $V$. Then $B = B_{f(\tau_l)} = B_{f(\tau_r)}$, and so $B\in V[G]\cap V[H] = V$. 

Furthermore, if $f\colon X\to Y$ is a reduction of $E$ to $F$, then the map $A\mapsto B$ is injective on potential invariants. Moreover, in this case $A$ can be defined from its image $B$ as follows
\begin{center}
    `for some (equivalently, any) $y\in Y$ in a generic extension,\\ if $B=B_y$ and $x\in X$ is such that $f(x)\mathrel{F}y$, then $A=A_x$'.
\end{center}
\end{example}

\begin{cor}\label{cor: reduction V(A)=V(B)}
For $E$ and $F$ as above, if $E\leq_B F$ and $A$ is a potential $E$-invariant in some generic extension, and $B$ is the potential $F$-invariant corresponding to it, then $V(A)=V(B)$, where $V(A)$ is the minimal transitive extension of $V$ containing $A$.
\end{cor}

\begin{example}[${E_0^\N}\not\leq_B$ CBER]
    Let us prove once again that $E_0^\N$ is not Borel reducible to a countable Borel equivalence relation, using the symmetric model $V(A)$ from Section~\ref{subsec: E3 unpinned}. 

    Assume for contradiction that there is a Borel reduction from $E_0^\N$ to a countable Borel equivalence relation $F$. Since $F$ is countable, the map $x\mapsto [x]_F$ is an absolute complete classification. By Corollary~\ref{cor: reduction V(A)=V(B)} we conclude that $V(A) = V(B)$ where $B$ is an $F$-class, that is, $B=[y]_F$ for some $y\in V(B)$. It follows that $V(A) = V(y)$, and therefore $V(A)$ satisfies choice, by Fact~\ref{fact: V(subset of V) AC}, a contradiction to Proposition~\ref{prop: no choice function E3}.
\end{example}
More subtle applications of this technique can be found in~\cite{Shani-reducibility-symmetric-models-21,Shani-countable-products,Anti-classification-CMMS,Panagiotopoulos-Shani-Bshifts,Shani-wreath-products, Allison-Shani-abelian-product}.

\bibliographystyle{alpha}
\bibliography{bibliography}

\end{document}